\documentclass[12pt]{amsart}

\usepackage[T1]{fontenc}
\usepackage{lmodern}
\usepackage{amssymb}
\usepackage{mathtools}
\usepackage{graphicx}
\usepackage{microtype}
\usepackage{enumitem}
\usepackage[all]{xy}
\usepackage[nobysame]{amsrefs}

\newcommand{\R}{\mathbb{R}}
\newcommand{\C}{\mathbb{C}}
\newcommand{\N}{\mathbb{N}}

\DeclareMathOperator{\rank}{rank}

\theoremstyle{plain}
\newtheorem{theorem}{Theorem}[section]
\newtheorem{lemma}[theorem]{Lemma}
\newtheorem{proposition}[theorem]{Proposition}
\newtheorem{corollary}[theorem]{Corollary}

\newtheorem{maintheorem}{Theorem}

\theoremstyle{definition}
\newtheorem{definition}[theorem]{Definition}

\theoremstyle{remark}
\newtheorem{remark}[theorem]{Remark}

\numberwithin{equation}{section}

\usepackage[hidelinks]{hyperref}

\title{superrigidity of rich representations}
\author[Alexandre Maldague]{Alexandre Maldague}
\address{Department of Mathematics, University of Illinois at Chicago}
\email{maldague@uic.edu}
\date{December 2026}

\hypersetup{
  pdftitle={superrigidity of rich representations},
  pdfauthor={Alexandre Maldague}
}

\begin{document}

\begin{abstract}
Let $G = \mathrm{SO}_0(n,1)$ or $\mathrm{SU}(n,1)$ for $n\geq 2$, and let $\Gamma < G$ be a lattice. We introduce a general superrigidity criterion for representations of $\Gamma$ into adjoint, $\R$-almost simple $\R$-algebraic groups. The criterion is formulated within the theory of algebraic representations of ergodic actions developed by Bader and Furman. As an application, we prove superrigidity of geodesically rich representations of real hyperbolic lattices into adjoint, $k$-almost simple $k$-algebraic groups, for $k = \R\text{ or }\C$, answering a question of Baldi--Miller--Stover--Ullmo in this setting.
\end{abstract}

\maketitle

\section{Introduction}\label{sec:introduction}

Margulis' \emph{superrigidity theorem} \cite{Margulis-discrete} asserts, roughly,
that finite-dimensional representations of irreducible
higher-rank lattices extend to continuous representations
of their ambient Lie groups, up to compact factors and
passage to covers.
One significant consequence is the \emph{arithmeticity}
of such lattices: up to commensurability, they are obtained from integral points of
algebraic groups defined over number fields.
Using the theory of harmonic maps, Corlette and Gromov--Schoen established
superrigidity for lattices in $\mathrm{Sp}(n,1)$, $n\geq2$,
and $F_4^{(-20)}$ \cites{Corlette,Gromov-Schoen}. In contrast, real and complex hyperbolic lattices need not be superrigid
\cites{JM87,Mostow-polyhedra}. Determining which
representations extend to the ambient group remains a largely
open problem; see \cite{Fisher-superrigidity}*{Question~3.15}.
In this paper, we develop Bader--Furman's theory of algebraic
representations of ergodic actions (AREA)~\cite{BF-AREA} in rank one,
continuing the ergodic-theoretic approach to superrigidity
initiated by Margulis.
We establish an extension criterion for representations of
real and complex hyperbolic lattices and deduce superrigidity
results for geodesically rich representations in both settings.

\subsection{Geodesically rich representations}
Let $G$ be $\mathrm{SO}_0(n,1)$ or $\mathrm{SU}(n,1)$, $\Gamma<G$ be a lattice, and $X$ denote the
symmetric space of $G$. Write
$S_\Gamma=\Gamma\backslash X$ for the associated locally
symmetric space. Adopting the conventions of
Bader--Fisher--Miller--Stover in
\cites{BFMS-real,BFMS-complex}, we use
\emph{geodesic subspace} of a finite volume (real or complex) hyperbolic manifold or orbifold to mean a properly immersed,
topologically closed, totally geodesic subspace.
A proper geodesic subspace is \emph{maximal} if it
is not contained in a proper geodesic subspace of
larger dimension.

\begin{definition}\label{def:georichlattice}
    The lattice $\Gamma$ is \emph{geodesically rich} if it is arithmetic and $S_{\Gamma}$ contains a proper geodesic subspace of real dimension at least 2.
\end{definition}
Equivalently, $\Gamma$ is geodesically rich precisely when
$S_\Gamma$ contains infinitely many maximal such subspaces. The forward implication follows from the density
of the commensurator of an arithmetic lattice; the converse
is the arithmeticity theorem of Bader--Fisher--Miller--Stover
\cites{BFMS-real,BFMS-complex}.\footnote{Independent proofs were given by Margulis--Mohammadi
\cite{MM-arithmeticity} for closed real hyperbolic
$3$-manifolds, and by Baldi--Ullmo
\cite{BU-arithmeticity} in the complex hyperbolic setting
for complex totally geodesic subvarieties.}

Baldi--Miller--Stover--Ullmo introduced the notion of geodesic richness for representations of $\Gamma$ in \cite{BMSU}, as a generalization of the representations studied in \cites{BFMS-real,BFMS-complex}. Informally, geodesic richness asks that the abundance of totally geodesic subspaces in $S_\Gamma$ be reflected in the algebraic structure of a representation.

Suppose the lattice $\Gamma$ is geodesically rich, and let $\{S_{\Gamma_i}\}_{i\in\N}$ be a sequence of distinct maximal geodesic subspaces of real dimension at least 2 in $S_\Gamma$. For each $i$, choose a totally geodesic lift
$Y_i\subset X$ of $S_{\Gamma_i}$ and set
$\Gamma_i=\mathrm{Stab}_\Gamma(Y_i)$, so that
$S_{\Gamma_i}=\Gamma_i\backslash Y_i$. We are interested in representations of $\Gamma$ whose restrictions to infinitely many of the subgroups $\Gamma_i$ are not Zariski dense in the target.

\begin{definition}\label{def:georichrep}
Let $k$ be a local field and $\mathbf H$ be an adjoint, $k$-almost simple $k$-algebraic group. Let $\rho: \Gamma\to\mathbf H(k)$ be a representation with unbounded, Zariski dense image. We say that $\rho$ is \emph{geodesically rich} (or simply \emph{rich} when clear from context) if the following are satisfied:
\begin{itemize}
    \item $\Gamma$ is geodesically rich, and
    \item for some sequence $\{S_{\Gamma_i}\}_{i\in\N}$ as above,
    \[
    \mathbf H_i\subsetneq \mathbf H\qquad\text{for all }i\in\N,
    \]
    where $\mathbf H_i\coloneqq \overline{\rho(\Gamma_i)}^{\,\mathrm{Zar}}$.
\end{itemize}
\end{definition}
Note that since $\mathbf H$ is connected, the condition $\mathbf H_i\subsetneq\mathbf H$ is equivalent to $\dim\mathbf H_i < \dim\mathbf H$, so this definition agrees with \cite{BMSU}*{Definition~1.8} in our setting.

Baldi--Miller--Stover--Ullmo asked whether rich representations
extend \cite{BMSU}*{Question~1.10}. As observed in \cite{BMSU}*{proof of Theorem~2.1}, the arguments of Bader--Fisher--Miller--Stover in \cites{BFMS-real,BFMS-complex} show that rich representations into \emph{compatible} target groups extend. The compatibility condition, recalled precisely in
\S\ref{subsec:proof-strategy}, restricts the algebraic
structure of the target relative to $G$.
For example, when $G=\mathrm{SO}_0(n,1)$ with $n\geq3$,
real algebraic targets with
$\mathbf H(\R)^\circ\simeq\mathrm{SO}_0(m,1)$
are incompatible with $G$ whenever $m>n$.

In the complex hyperbolic setting,
Baldi--Miller--Stover--Ullmo also proved extension
assuming cohomological rigidity,
$H^1(\Gamma,\operatorname{Ad}_{\mathbf H}\circ\rho)=0$,
when richness is witnessed by complex totally geodesic
subspaces \cite{BMSU}*{Theorem~1.13(2)}.

Our main result gives an affirmative answer for real
hyperbolic lattices with adjoint, almost simple targets
over $\R$ or $\C$.
\begin{maintheorem}\label{thm:main}
Let $G$ be $\mathrm{SO}_0(n,1)$ for $n\geq 3$, and $\Gamma < G$ be an arithmetic lattice. Suppose that $k = \R\text{ or }\C$, $\mathbf H$ is an adjoint, $k$-almost simple $k$-algebraic group, and $\rho: \Gamma\to \mathbf H(k)$ is a rich representation. Then $\rho$ extends to a continuous homomorphism from $G$ to $\mathbf H(k)$.
\end{maintheorem}

The case $k=\C$ follows from the case $k=\R$ by
restriction of scalars; see Remark~\ref{rem:CtoR}.
Theorem~\ref{thm:main} also has a geometric interpretation.
With $G$, $\Gamma$, $k$, and $\mathbf H$ as in the theorem,
if a representation $\rho:\Gamma\to\mathbf H(k)$ has
unbounded, Zariski dense image and does not extend to $G$,
then, for all but finitely many maximal proper geodesic subspaces of real dimension at least 2, the stabilizer in $\Gamma$ of any lift to $X$ has Zariski dense image in $\mathbf H$. In particular, the nonextendable representations in the bending and bulging families of lattice deformations
\cites{JM87,BM-convex-bending} are not geodesically rich.

\subsection{An AREA criterion for superrigidity}
The proof of Theorem~\ref{thm:main} combines a general superrigidity criterion in the AREA framework with a construction used by Bader--Fisher--Miller--Stover in their proofs of arithmeticity.

To formulate the criterion, we work over $\R$ and begin with a certain measurable
boundary map associated with $\rho$. Let $P<G$ be a
minimal parabolic subgroup with unipotent radical $U$,
and let $\mathbf Q<\mathbf H$ be a minimal
$\R$-parabolic subgroup. Combining the classical amenability argument \cite{Zimmer1984}*{Section~5.1}
with a strengthened form of double ergodicity of $\Gamma\curvearrowright G/P$,
Bader--Furman \cite{BF-boundaries}*{Theorem~3(i)}
establish the existence of an essentially unique measurable
$\Gamma$-equivariant boundary map
\[
\phi:G/P\to(\mathbf H/\mathbf Q)(\R).
\]
The AREA framework provides an $\R$-algebraic subgroup
$\mathbf J_P\subseteq\mathbf Q$ and a measurable
$\Gamma$-equivariant map
\[
\Phi_P:G\to(\mathbf H/\mathbf J_P)(\R)
\]
whose composition with the natural projection to
$(\mathbf H/\mathbf Q)(\R)$ agrees almost everywhere
with $g\mapsto\phi(gP)$.
The map $\Phi_P$ is also equivariant under right
translation by $P$, with the action on its target
given by a continuous homomorphism
\[
\tau_P:P\to
(N_{\mathbf H}(\mathbf J_P)/\mathbf J_P)(\R).
\]
The triple $(\mathbf J_P,\Phi_P,\tau_P)$
is the \emph{$P$-gate} associated with $\rho$, whose precise
definition we recall in Section~\ref{sec:AREA}.
Our criterion concerns whether $\tau_P(U)$ is nontrivial.

\begin{maintheorem}\label{thm:mainAREA}
Let $G$ be $\mathrm{SO}_0(n,1)$ or $\mathrm{SU}(n,1)$ for $n\geq 2$, and let $\Gamma < G$ be a lattice. Suppose that $\mathbf H$ is an adjoint, $\R$-almost simple $\R$-algebraic group, and $\rho: \Gamma\to \mathbf H(\R)$ is a homomorphism with unbounded, Zariski dense image. If $G = \mathrm{SU}(n,1)$, assume additionally that $\mathbf H$ has $\R$-rank one or is $\R$-split.

Let $P<G$ be a minimal parabolic subgroup with unipotent
radical $U$, and let $(\mathbf J_P,\Phi_P,\tau_P)$ be the
$P$-gate associated with $\rho$. Then $\rho$ extends to a
continuous homomorphism
$\widehat{\rho}:G\to\mathbf H(\R)$ if and only if
\[
\tau_P(U)\neq\{e\}.
\]
\end{maintheorem}
\begin{remark}
Theorem~\ref{thm:mainAREA} also yields the conclusion of
Theorem~\ref{thm:main} for $G=\mathrm{SU}(n,1)$, $n\geq 2$,
and $k=\R$, provided that $\mathbf H$ has $\R$-rank one or
is $\R$-split. Establishing the remaining case concerning higher-rank non-split targets would extend Theorem~\ref{thm:main}
to complex hyperbolic lattices, with the $k=\C$ case again
following by restriction of scalars.
\end{remark}

\subsection{Proof strategy and further directions}\label{subsec:proof-strategy}

Theorem~\ref{thm:main} follows from
Theorem~\ref{thm:mainAREA}, Remark~\ref{rem:CtoR},
and the following consequence of
Bader--Fisher--Miller--Stover's work
in \cites{BFMS-real,BFMS-complex}.

\begin{proposition}\label{prop:rich-gate}
Let $G=\mathrm{SO}_0(n,1)$, $n\geq3$, or
$G=\mathrm{SU}(n,1)$, $n\geq2$, and let
$\Gamma<G$ be a lattice.
Let $k$ be a local field of characteristic zero,
$\mathbf H$ an adjoint, $k$-almost simple
$k$-algebraic group, and
$\rho:\Gamma\to\mathbf H(k)$ a geodesically rich
representation.

Let $P<G$ be a minimal parabolic subgroup with
unipotent radical $U$, and let $\tau_P$ be the
homomorphism associated with the $P$-gate.
Then there exists a nontrivial subgroup $U^*<U$
such that
\begin{equation}\label{eq:rich-gate-inclusion}
\overline{\tau_P(U^*)}^{\,\mathrm{Zar}}
\subsetneq
\overline{\tau_P(U)}^{\,\mathrm{Zar}}.
\end{equation}
In particular, $\tau_P(U)\neq\{e\}$.
\end{proposition}

Bader--Fisher--Miller--Stover achieve this by translating the geometric input of richness into the existence of another $\Gamma$-equivariant measurable map of the form
\[
\Psi: G\to(\mathbf H/\mathbf L)(k),
\]
which is also $W$-invariant, where $\mathbf L < \mathbf H$ is a proper $k$-algebraic subgroup and $W < G$ is a noncompact connected almost simple subgroup. The subgroup $W$ is chosen so that
\[
U^* = W\cap U\neq \{e\},\qquad \langle W,U\rangle = G.
\]
For example, when $G = \mathrm{SO}_0(n,1)$, $W$ is conjugate to the standard subgroup $\mathrm{SO}_0(m,1)$ for some $2\leq m\leq n-1$, acting transitively on a totally geodesic copy of $\mathbb{H}^m\subset\mathbb{H}^n$.

This translation relies on deep results from homogeneous dynamics, including Ratner's classification of ergodic invariant measures for unipotent flows and the work of Mozes--Shah on limits of such measures. The AREA framework then allows us to compare $\Psi$ with the $P$-gate and use the $W$-invariance of $\Psi$ to establish \eqref{eq:rich-gate-inclusion}. We discuss this construction and the proof of Proposition~\ref{prop:rich-gate} in greater detail in Section~\ref{sec:BFMS}.

Many of the targets encountered in
Bader--Fisher--Miller--Stover's arithmeticity arguments
satisfy an algebraic condition that rules out
\eqref{eq:rich-gate-inclusion} unless
$\mathbf J_P=\{e\}$.
This condition is expressed by their notion of
\emph{compatibility with $G$}. A pair $(k,\mathbf H)$, consisting of a local field $k$
and a $k$-algebraic group $\mathbf H$, is
compatible with $G$ if, for every
nontrivial $k$-algebraic subgroup $\mathbf J<\mathbf H$
and every continuous homomorphism
\[
\tau:P\to
\left(N_{\mathbf H}(\mathbf J)/\mathbf J\right)(k),
\]
we have
\[
\overline{\tau(U')}^{\,\mathrm{Zar}}
=
\overline{\tau(U)}^{\,\mathrm{Zar}}
\]
for every nontrivial subgroup $U'<U$. For nonarchimedean $k$, compatibility is automatic:
every continuous homomorphism $\tau$ as above is
trivial on $U$, since $U$ is connected and
$(N_{\mathbf H}(\mathbf J)/\mathbf J)(k)$ is totally
disconnected
\cite{BFMS-complex}*{Proposition~3.2}. When the pair $(k,\mathbf H)$ is compatible with $G$, \eqref{eq:rich-gate-inclusion} forces $\mathbf J_P = \{e\}$. Bader--Furman treat this case in \cite{BF-extension}*{Section~5}, showing that $\rho$ extends to $G$.

The strict inclusion \eqref{eq:rich-gate-inclusion}
implies $\tau_P(U)\neq\{e\}$ without any compatibility
assumption. For $k=\R$, the new observation in
Theorem~\ref{thm:mainAREA} is that this nontriviality
already forces extension in considerable generality,
without the algebraic restrictions on the target
imposed by compatibility with $G$.
Our proof strategy is inspired by Bader--Fisher--Miller--Stover's
treatment of the case $G=\mathrm{SU}(n,1)$ and
$\mathbf H(\R)\cong\mathrm{PU}(n,1)$, an incompatible
target that appears in their proof of arithmeticity. In that case, they identify the
possible gate subgroups $\mathbf J_P$ and use this
information to show that the boundary map $\phi$
preserves \emph{chains}, the boundaries of complex geodesics
in $\mathbb{CH}^n$ \cite{BFMS-complex}*{Section~6}. Pozzetti's chain rigidity theorem \cite{Pozzetti2015}
then implies that $\phi$ is essentially rational,
from which the extension of $\rho$ follows.

Assuming that $\tau_P(U)\neq\{e\}$, we derive an
inversion relation for $\phi$ from the boundary action
of a Weyl element of $G$. In particular, since this inversion is intrinsic to $G/P$, we are able to carry out most
of the case analysis in Theorem~\ref{thm:mainAREA}
without classifying the possible gate subgroups
$\mathbf J_P$. In the real hyperbolic case, the inversion relation forces a positive-dimensional $\mathbf J_P$ to have orbits in $(\mathbf H/\mathbf Q)(\R)$
that are ``too large'', leading to a contradiction and ultimately proving
$\mathbf J_P=\{e\}$. In the complex hyperbolic case, when $\mathbf H$ is split, the algebraic structure of the minimal parabolic $\mathbf Q$ forces $\tau_P(U) = \{e\}$, contradicting our initial assumption. For rank-one targets, comparison of the inversions on $G/P$ and
$(\mathbf H/\mathbf Q)(\R)$ reduces the argument to the case
$\mathbf H(\R)\cong\mathrm{PU}(n,1)$.
This case is already resolved by arguments in \cite{BFMS-complex}, but we provide an alternative proof that shows essential rationality of $\phi$ directly from the inversion relation. We carry out the proof of Theorem~\ref{thm:mainAREA} and deduce Theorem~\ref{thm:main} in Section~\ref{sec:proof}.

Our criterion suggests two approaches to establishing
superrigidity, both aimed at proving that
$\tau_P(U)\neq\{e\}$:
\begin{itemize}
    \item use geometric or dynamical assumptions on
    $\Gamma$ and $\rho$ to construct a $\Gamma$-equivariant
    map with additional invariance properties, and compare
    this map with the $P$-gate, as in the case of geodesically
    rich representations; or

    \item construct directly a measurable map
    $\Phi:G\to(\mathbf H/\mathbf J)(\R)$ with the same
    equivariance properties as the $P$-gate, but which
    is not $U$-invariant.
\end{itemize}
The second construction also forces
$\tau_P(U)\neq\{e\}$, as we explain in
Section~\ref{sec:AREA}. The first approach has already been developed in related
settings. Miller adapts it to infinite-volume convex
cocompact real hyperbolic manifolds with Fuchsian ends
\cite{Miller-infinite-volume}, while Solan uses the
superrigidity machinery of Bader--Fisher--Miller--Stover
in his proof of a gap in critical exponents for
geometrically finite Kleinian groups
\cite{Solan-critical-gap}.

\smallskip
\noindent\textbf{AI assistance.} AI tools assisted in editing the exposition, literature search, and verifying proofs. The central mathematical ideas behind the proof, described above, were developed without AI assistance. I have asked AI to use the inversion relation at the heart of our proof to resolve the remaining higher-rank, non-split target case in the complex hyperbolic setting, but have decided not to include that output in this version of the manuscript.

\section{AREA -- Algebraic Representations of Ergodic Actions}\label{sec:AREA}
We recall the parts of Bader--Furman's theory of algebraic representations of ergodic actions (AREA) that will be used in subsequent sections. For further details, see \cites{BF-AREA,BF-products,BF-extension}.

Throughout this section, let $G$ be a connected noncompact simple real Lie group with finite center, and let $\Gamma<G$ be a lattice. Fix a local field $k$ of characteristic zero, a $k$-algebraic group $\mathbf H$, and a representation
\[
\rho:\Gamma\to\mathbf H(k).
\]
All definitions considered below are understood relative to $\rho$, and all almost-everywhere statements on $G$ refer to Haar measure.
\begin{definition}\label{def:AREAgate}
For a closed subgroup $T<G$, a \emph{$T$-algebraic representation of $G$} is a quadruple $(\mathbf I,\mathbf V,\Phi,\tau)$,
where:
\begin{itemize}
    \item $\mathbf I$ is a $k$-algebraic group;
    \item $\mathbf V$ is a $k$-($\mathbf H\times\mathbf I$)-variety with commuting algebraic
    left $\mathbf H$- and faithful right $\mathbf I$-actions;
    \item $\tau:T\to\mathbf I(k)$ is a homomorphism with Zariski dense image;
    \item $\Phi:G\to\mathbf V(k)$ is an almost everywhere defined
    measurable map;
\end{itemize}
and these data satisfy
\[
    \Phi(\gamma gt)=\rho(\gamma)\Phi(g)\tau(t)
\]
for every $\gamma\in\Gamma$, every $t\in T$, and almost every
$g\in G$.
\end{definition}

Let $(\mathbf I_i,\mathbf V_i,\Phi_i,\tau_i)$, $i=1,2$, be
$T$-algebraic representations of $G$, and set
\[
    \mathbf I_{1,2}
    =
    \overline{\{(\tau_1(t),\tau_2(t)):t\in T\}}^{\,\mathrm{Zar}}
    \leq \mathbf I_1\times\mathbf I_2.
\]
We let $\mathbf I_{1,2}$ act on each $\mathbf V_i$ through the
corresponding coordinate projection.
A \emph{morphism} from the first representation to the second
is an $(\mathbf H\times\mathbf I_{1,2})$-equivariant
$k$-morphism $F:\mathbf V_1\to\mathbf V_2$ satisfying
\[
    \Phi_2=F\circ\Phi_1
    \qquad\text{almost everywhere}.
\]
With these morphisms, the $T$-algebraic representations of $G$ form a category.

\begin{definition}\label{def:cosetAREA}
A $T$-algebraic representation $(\mathbf I,\mathbf V,\Phi,\tau)$
is called a \emph{coset $T$-algebraic representation} if it admits
a presentation with
\[
    \mathbf V=\mathbf H/\mathbf J,
    \qquad
    \mathbf I\leq N_{\mathbf H}(\mathbf J)/\mathbf J,
\]
where $\mathbf J\leq\mathbf H$ and $\mathbf I$ are $k$-algebraic
subgroups, the left $\mathbf H$-action is the natural one, and
the right $\mathbf I$-action is induced by right translations
of $N_{\mathbf H}(\mathbf J)/\mathbf J$.
\end{definition}

We record a coset representation in this form as
$(\mathbf J,\Phi,\tau)$, where
\[
    \Phi:G\to(\mathbf H/\mathbf J)(k),
    \qquad
    \tau:T\to
    \bigl(N_{\mathbf H}(\mathbf J)/\mathbf J\bigr)(k).
\]
The auxiliary group is recovered as
$\mathbf I=\overline{\tau(T)}^{\,\mathrm{Zar}}\subseteq N_{\mathbf H}(\mathbf J)/\mathbf J$.

\begin{theorem}[\cite{BF-extension}, Theorem~4.3]
Suppose the $T$-action on $G/\Gamma$ is weakly mixing. Then the category of $T$-algebraic representations of $G$ has an initial object and this initial object is a coset $T$-algebraic representation.
\end{theorem}

In particular, when $T<G$ is noncompact, the Howe--Moore theorem implies that $T\curvearrowright G/\Gamma$ is mixing, so the preceding theorem applies.

\begin{definition}\label{def:Tgate}
For a noncompact closed subgroup $T<G$, a \emph{$T$-gate} is an initial object in the category of $T$-algebraic representations of $G$. We denote a chosen coset presentation by $(\mathbf J_T,\Phi_T,\tau_T)$.
\end{definition}

Any two $T$-gates are uniquely isomorphic. We will use the following conjugation of coset
presentations. Let $(\mathbf J,\Phi,\tau)$ be a coset $T$-algebraic representation and $h\in\mathbf H(k)$. Setting $\mathbf J^h = h\mathbf J h^{-1}$, the $\mathbf H$-equivariant $k$-isomorphism
\[
\pi_h: \mathbf H/\mathbf J\to\mathbf H/\mathbf J^h,\qquad x\mathbf J\mapsto xh^{-1}\mathbf J^h
\]
identifies $(\mathbf J,\Phi,\tau)$ with the conjugate representation
\[
(\mathbf J,\Phi,\tau)^h\coloneqq (\mathbf J^h, \pi_h\circ \Phi, \mathrm{inn}(h)\circ \tau),
\]
where $\mathrm{inn}(h):N_{\mathbf H}(\mathbf J)/\mathbf J\to N_{\mathbf H}(\mathbf J^h)/\mathbf J^h$ denotes the $k$-isomorphism $n\mathbf J\mapsto n^h\mathbf J^h$.

By Proposition~\ref{prop:singleHorbit} below, we can suppose without loss of generality that
\[
\Phi_T(g)\in \mathbf H(k)\cdot e\mathbf J_T\qquad\text{for almost every }g\in G.
\]
With this normalization, coset presentations of the $T$-gate are unique up to $\mathbf H(k)$-conjugation.

The gates for nested subgroups are related as follows.

\begin{lemma}\label{lem:AREAsubgrps}
    Let $S\leq T < G$ be noncompact closed subgroups. There is a unique $\mathbf H$-equivariant $k$-morphism
    \[
    F: \mathbf H/\mathbf J_S\to \mathbf H/\mathbf J_T
    \]
    such that $\Phi_T = F\circ\Phi_S$ almost everywhere. For normalized gate presentations, after conjugating the $T$-gate if necessary, we can suppose without loss of generality that $\mathbf J_S\leq\mathbf J_T$ and that $F$ is the natural quotient map.
\end{lemma}

\begin{proof}
    Taking the restriction $\tau_T|_S$ and auxiliary group $\mathbf I =\overline{\tau_T(S)}^{\,\mathrm{Zar}}$, we can regard the $T$-gate as a coset $S$-algebraic representation. By initiality of the $S$-gate, there exists an $\mathbf H$-equivariant $k$-morphism
    \[
     F: \mathbf H/\mathbf J_S\to \mathbf H/\mathbf J_T
    \]
    satisfying $F\circ \Phi_S=\Phi_T$ almost everywhere. Uniqueness of $F$ follows from homogeneity: any two such morphisms agree at $\Phi_S(g)$ for almost every $g\in G$, and $\mathbf H$-equivariance forces equality everywhere.

    Now suppose that $\Phi_S,\Phi_T$ have been normalized so that \[
    \Phi_S(g)\in\mathbf H(k)\cdot e\mathbf J_S,
    \qquad
    \Phi_T(g)\in\mathbf H(k)\cdot e\mathbf J_T
\]
for almost every $g\in G$. Then there exists $h\in \mathbf H(k)$ such that
    \[
    F(e\mathbf J_S) = h\mathbf J_T.
    \]
    By $\mathbf H$-equivariance of $F$, this implies $\mathbf J_S\leq \mathbf J_T^h$. Replacing the $T$-gate by its $h$-conjugate makes $\pi_h\circ F$ the natural quotient map.
\end{proof}

The following result allows us to build up the equivariance of a gate. It parallels the use of centralizers in the classical superrigidity arguments of Margulis and Zimmer: for a gate, equivariance extends to the full normalizer of the input subgroup.

\begin{theorem}[\cite{BF-extension}*{Theorem~4.6}]
\label{thm:AREAnormalizer}
Let $T<G$ be a noncompact closed subgroup, and let
$(\mathbf J_T,\Phi_T,\tau_T)$ be a $T$-gate.
Set $N=N_G(T)$.
There is a unique continuous homomorphism
\[
    \overline{\tau}_T:N\longrightarrow
    \bigl(N_{\mathbf H}(\mathbf J_T)/\mathbf J_T\bigr)(k)
\]
extending $\tau_T$ such that $(\mathbf J_T,\Phi_T,\overline{\tau}_T)$ is an $N$-gate.
\end{theorem}

Note that Theorem~\ref{thm:AREAnormalizer} implies the equivariance homomorphism $\tau_T$ of a $T$-gate is itself continuous; see \cite{BF-products}*{proof of Theorem~4.7} for details.

As observed in \cite{BFMS-complex}*{Lemma~4.4}, we can iterate extension via normalizers along a chain.
\begin{corollary}[\cite{BFMS-complex}*{Lemma~4.4}]\label{cor:AREAchain}
    Let
\[
    T=T_0\triangleleft T_1\triangleleft\cdots
    \triangleleft T_m=T'
\]
be a finite chain of closed subgroups of $G$, with $T$ noncompact.
Every $T$-gate $(\mathbf J_T,\Phi_T,\tau_T)$ extends to a
$T'$-gate $(\mathbf J_T,\Phi_T,\tau_{T'})$, with
$\tau_{T'}|_T=\tau_T$.
\end{corollary}

This passage to normalizers is particularly useful in our real rank one setting. For a minimal parabolic subgroup $P<G$ with Langlands decomposition $P=MAU$, where $A<G$ is a maximal $\R$-split torus, the centralizer $Z_G(A)=MA$ is contained in $P$. However, $N_G(A)$ contains a representative of the nontrivial Weyl element, so $\langle P,N_G(A)\rangle = G$. This additional equivariance plays an important role in Bader--Fisher--Miller--Stover's application of the AREA framework in \cites{BFMS-real,BFMS-complex}, as well as in our proofs of Theorems~\ref{thm:main} and \ref{thm:mainAREA} in \S\ref{sec:proof}.

The following proposition is a consequence of observations of
Bader--Furman; see \cite{BF-extension}*{the end of the proof
of Theorem~1.3}. We include a short proof for completeness.

\begin{proposition}\label{prop:JTrivial}
Let $P<G$ be a minimal parabolic subgroup, and let
$(\mathbf J_P,\Phi_P,\tau_P)$ be a $P$-gate.
If $\mathbf J_P=\{e\}$, then $\rho$ extends to a continuous
homomorphism $\widehat{\rho}:G\to\mathbf H(k)$.
\end{proposition}

\begin{proof}
    Let $A<P$ be a maximal $\R$-split torus with gate $(\mathbf J_A,\Phi_A,\tau_A)$. Viewing the $P$-gate as an $A$-algebraic representation, there is an $\mathbf H$-equivariant $k$-morphism
    \[
    F:\mathbf H/\mathbf J_A\to \mathbf H
    \]
    satisfying $F\circ\Phi_A = \Phi_P$ almost everywhere. Since the left $\mathbf H$-action on $\mathbf H$ is free,
$\mathbf H$-equivariance of $F$ forces
$\mathbf J_A=\{e\}$. Hence $F$ is a $k$-isomorphism and we can view $(\{e\},\Phi_P,\tau_P|_A)$ as the $A$-gate.

    By Theorem~\ref{thm:AREAnormalizer}, there exists an extension $\overline{\tau}:N_G(A)\to\mathbf H(k)$ of $\tau_P|_A$ with respect to which $\Phi_P$ is $N_G(A)$-equivariant. By the Bruhat decomposition,
\[
    G=P\cdot N_G(A)\cdot P,
\]
and hence $\langle P,N_G(A)\rangle=G$.

Thus $\Phi_P$ is right-equivariant with respect to groups that together generate all of $G$. Applying \cite{BF-extension}*{Lemma~5.1}, there exists a continuous homomorphism $\tau:G\to \mathbf H(k)$ such that
\[
\Phi_P(gx)=\Phi_P(g)\cdot \tau(x)
\]
for every $x\in G$ and almost every $g\in G$. Then there exists $h\in \mathbf H(k)$ such that
\[
\Phi_P(g) = h\cdot\tau(g)\qquad\text{for almost every }g\in G.
\]
By $\Gamma$-equivariance of $\Phi_P$, this implies
\[
\rho(\gamma)=h\tau(\gamma)h^{-1}\qquad\text{for every }\gamma\in\Gamma,
\]
so $\widehat{\rho}(g) = h\tau(g)h^{-1}$ is the desired extension.
\end{proof}

Next, we formally justify the convention established above of normalizing the gate map.

\begin{proposition}\label{prop:singleHorbit}
Assume $k=\R$ or $\C$.
Let $T<G$ be a noncompact closed subgroup, and let
$(\mathbf J_T,\Phi_T,\tau_T)$ be a $T$-gate.
Then the essential image of $\Phi_T$ is contained in a single
$\mathbf H(k)$-orbit in $(\mathbf H/\mathbf J_T)(k)$.
Moreover, the coset presentation of the gate may be chosen so that
\[
    \Phi_T(g)\in\mathbf H(k)\cdot e\mathbf J_T
    \qquad\text{for almost every }g\in G.
\]
\end{proposition}

\begin{proof}
    Write $\mathbf X = \mathbf H/\mathbf J_T$. By \cite{BFGW}*{Proposition~5.2}, the orbit space
    \[
    D\coloneqq \mathbf H(k)\backslash\mathbf X(k)
    \]
    is finite, and each $\mathbf H(k)$-orbit in $\mathbf X(k)$ is open and closed. Let $q:\mathbf X(k)\to D$ denote the orbit projection.

    Since $\Phi_T$ is $\Gamma$-equivariant, $q\circ\Phi_T$ is $\Gamma$-invariant and descends to a measurable map
    \[
    f:\Gamma\backslash G\to D.
    \]
    The right action through $\tau_T$ induces a continuous permutation action of $T$ on $D$, with respect to which $f$ is equivariant.

    Within the AREA framework, the above data constitutes an \emph{algebraic representation of the Lebesgue $T$-space} $\Gamma\backslash G$. Here we are viewing $D$ as a finite $k$-algebraic variety and its permutation group as a finite $k$-algebraic group. Since $T$ is noncompact, the action $T\curvearrowright \Gamma\backslash G$ is weakly mixing, and \cite{BF-extension}*{Proposition~3.3} tells us that $f$ is essentially constant. Thus the essential image of $\Phi_T$ is contained in a single $\mathbf H(k)$-orbit.

    Let $x\in \mathbf X(k)$ be an element of this orbit and let $\mathbf J = \mathrm{Stab}_{\mathbf H}(x)$. The orbit map
    \[
    O_x:\mathbf H/\mathbf J\to \mathbf X,\qquad h\mathbf J\mapsto h\cdot x,
    \]
    is an $\mathbf H$-equivariant $k$-isomorphism. Transporting the right actions via $O_x^{-1}$ induces a $k$-isomorphism
    \[
    \theta_x: N_{\mathbf H}(\mathbf J_T)/\mathbf J_T\to N_{\mathbf H}(\mathbf J)/\mathbf J,
    \]
    and the data
    \[
    (\mathbf J, O_x^{-1}\circ \Phi_T, \theta_x\circ \tau_T)
    \]
    is an isomorphic presentation of the $T$-gate, with
    \[
    O_x^{-1}\circ \Phi_T(g)\in \mathbf H(k)\cdot e\mathbf J\qquad\text{for almost every }g\in G.
    \]
\end{proof}

In \S\ref{sec:proof}, it will be convenient to eventually abandon the boldface notation and work directly with the real points of real algebraic groups. More precisely, over $\R$, with $P<G$ a minimal parabolic subgroup, we can regard $\Phi_P$ as a map into $H/J_P$ that is equivariant on the right with respect to a continuous homomorphism $\tau_P:P\to N_H(J_P)/J_P$, where
\[
H=\mathbf H(\R),\;\;J_P = \mathbf J_P(\R),\;\;N_H(J_P) = N_{\mathbf H}(\mathbf J_P)(\R).
\]
This is justified by the following remark.

\begin{remark}[Real points]\label{rem:realpts}
    Suppose $k=\R$, and let $(\mathbf J_P,\Phi_P,\tau_P)$ be a $P$-gate, normalized as in Proposition~\ref{prop:singleHorbit}. The natural map
    \[
    H/J_P\to (\mathbf H/\mathbf J_P)(\R)
    \]
    identifies $H/J_P$ homeomorphically with the orbit $H\cdot e\mathbf J_P$; see \cite{BF-products}*{Proposition~2.1}. Thus we can regard $\Phi_P$ as a measurable map into $H/J_P$.

    By $P$-equivariance of $\Phi_P$, $\tau_P(P)$ preserves this orbit and must lie in the image of the natural topological embedding
    \[
    N_{\mathbf H}(\mathbf J_P)(\R)/J_P\to (N_{\mathbf H}(\mathbf J_P)/\mathbf J_P)(\R).
    \]
    Hence $\tau_P$ is a continuous homomorphism into $N_{\mathbf H}(\mathbf J_P)(\R)/J_P$. Using minimality of the gate stabilizer (see \cite{BF-extension}*{proof of Theorem~4.3}), it is straightforward to show
    \[
    \mathbf J_P = \overline{\mathbf J_P(\R)}^{\,\mathrm{Zar}},
    \]
    which in turn implies $N_{\mathbf H}(\mathbf J_P)(\R) = N_H(J_P)$.
\end{remark}

We finish with an elementary consequence of initiality.

\begin{remark}\label{rem:AREA-invariance}
    If a $P$-algebraic representation of $G$ has an associated
map that is not right $U$-invariant, then
$\tau_P(U)\neq\{e\}$.
Indeed, every such map factors through $\Phi_P$ by
initiality, whereas $\tau_P(U)=\{e\}$ would make
$\Phi_P$, and hence every such map, right $U$-invariant.
\end{remark}

\section{Geodesic richness and invariant measures}\label{sec:BFMS}

The purpose of this section is to explain how the arguments in Bader--Fisher--Miller--Stover \cites{BFMS-real,BFMS-complex} imply Proposition~\ref{prop:rich-gate}. We divide the argument into three steps.
\begin{enumerate}
    \item The richness condition provides a probability measure $\mu$
on a certain projective bundle over $\Gamma\backslash G$ such that
\begin{itemize}
    \item $\mu$ is invariant and ergodic under the action of a
    noncompact connected almost simple subgroup $W<G$;
    \item $\mu$ projects to Haar measure on
    $\Gamma\backslash G$.
\end{itemize}
    \item By disintegrating $\mu$ along the fibers of the bundle projection to $\Gamma\backslash G$ and using standard tools from the ergodic theory of algebraic groups, we obtain a
    $\Gamma$-equivariant, $W$-invariant measurable map
    \[
        \Psi:G\longrightarrow(\mathbf H/\mathbf L)(k),
    \]
    where $\mathbf L<\mathbf H$ is a proper
    $k$-algebraic subgroup.
    \item Comparing $\Psi$ with the $P$-gate gives the strict inclusion in \eqref{eq:rich-gate-inclusion}.
\end{enumerate}

We recall the main ideas behind the first two steps and give a complete proof of the final implication.

\subsection{Construction of the invariant measure}
Translating the richness condition into the existence of an
invariant measure uses heavy machinery from homogeneous
dynamics. For details, see
\cite{BFMS-real}*{\S3} and \cite{BFMS-complex}*{\S8};
we follow the streamlined presentation in
\cite{BMSU}*{proof of Theorem~2.1}, which adapts the
construction to the setting of rich representations.
\begin{proposition}\label{prop:invariant-measure}
Assume the hypotheses of Proposition~\ref{prop:rich-gate}.
There exist a closed, noncompact, connected almost simple
subgroup $W<G$, a faithful irreducible
representation $\mathbf H\to\mathrm{SL}(V)$ on a $k$-vector space $V$ of dimension
at least two, and a $W$-invariant, $W$-ergodic probability
measure $\mu$ on
\[
    \Gamma\backslash\bigl(G\times\mathbb{P}(V)\bigr)
\]
that projects to Haar measure on
$\Gamma\backslash G$.
\end{proposition}
\begin{proof}[Outline of the construction]
The idea is to lift an equidistributing sequence of homogeneous measures on $\Gamma\backslash G$ to a common projective bundle, where their weak-$*$ limits
provide $W$-invariant probability measures projecting to
Haar measure on $\Gamma\backslash G$.

\medskip
\noindent\emph{1. Homogeneous measures and equidistribution.}
Choose a sequence $\{S_{\Gamma_i}\}_{i\in\N}$ of distinct maximal proper totally geodesic subspaces witnessing the richness of $\rho$. After passing to a subsequence, we may assume that their
lifts to the symmetric space $X$ are $G$-conjugate,
and hence have the same \emph{type}
(real or complex hyperbolic, of a fixed dimension).
Let $W<G$ be the standard noncompact connected almost
simple subgroup associated with this common type.

Each $S_{\Gamma_i}$ is the projection of a closed $N_G(W)$-orbit of finite volume in $\Gamma\backslash G$. Applying Ratner's measure-classification theorem to $W$-ergodic components of the associated homogeneous measures provides elements $g_i\in G$ and closed subgroups $W\leq S_i\leq N_G(W)$ such that the closed orbit
\[
    X_i=\Gamma\backslash\Gamma g_iS_i
    \subset\Gamma\backslash G
\]
projects to $S_{\Gamma_i}$ and carries a homogeneous, $W$-ergodic probability measure $\nu_i$.

By results of Dani--Margulis \cite{Dani-Margulis} and Mozes--Shah \cite{Mozes-Shah}, together with the maximality of the distinct $S_{\Gamma_i}$, we may pass to a further subsequence such that the
measures $\nu_i$ converge weak-$*$ to
$\operatorname{Haar}(\Gamma\backslash G)$.

\medskip
\noindent\emph{2. Choosing a common representation.}
Recall from Definition~\ref{def:georichrep} that each $\mathbf H_i=\overline{\rho(\Gamma_i)}^{\,\mathrm{Zar}}$ is a $k$-defined noncompact proper subgroup of $\mathbf H$. Passing to a subsequence, we may assume that $d\coloneqq\dim\mathbf H_i$ is independent of $i$, with $0 <d<\dim\mathbf H$. We write $\mathfrak{h}=\operatorname{Lie}(\mathbf H)$ and $\mathfrak{h}_i=\operatorname{Lie}(\mathbf H_i)$. Under  the $d$th exterior power of the adjoint representation, each $\mathbf H_i$ preserves the line
\[
\ell_i=\bigwedge\nolimits^d\mathfrak{h}_i
    \subset \bigwedge\nolimits^d\mathfrak{h}.
\]

Note that since $\mathfrak{h}$ is simple, none of the $\ell_i$ are $\mathbf H$-invariant. Hence each $\ell_i$ projects nontrivially
to some nontrivial irreducible $k$-summand of
$\bigwedge^d\mathfrak{h}$. There are only finitely many such summands, so after passing to a subsequence, we may choose a common summand $V$ for each $i$. Since $\mathbf H$ is adjoint and $k$-almost simple, the corresponding representation $\mathbf H\to \mathrm{SL}(V)$ is faithful, and $\dim_k V\geq 2$. The projected lines determine points $x_i\in\mathbb{P}(V)$
fixed by $\rho(\Gamma_i)$.

\medskip
\noindent\emph{3. Lifting the measures and passing to a limit.}
Consider the suspension
\[
q:\Gamma\backslash \bigl(G\times\mathbb{P}(V)\bigr)\to\Gamma\backslash G,
\]
where $\Gamma$ acts diagonally by $\gamma\cdot(g,x)=(\gamma g,\rho(\gamma)x)$. The $W$-action on the suspension is induced by right translation on the first factor. Since $\rho(\Gamma_i)$ fixes $x_i$ and $\Gamma\cap S_i^{g_i}\leq \Gamma_i$, the formula
\[
\sigma_i(\Gamma g_i s)=\Gamma(g_i s,x_i),
    \qquad s\in S_i,
\]
defines a $W$-equivariant section of $q$ over $X_i$. Thus $\mu_i=(\sigma_i)_*\nu_i$ is a $W$-invariant
probability measure satisfying $q_*\mu_i=\nu_i$. Compactness of the fibers of $q$ and convergence of the
$\nu_i$ ensure that a subsequence of $(\mu_i)$ converges
weak-$*$ to a $W$-invariant probability measure
projecting to Haar measure.
Since Haar measure is $W$-ergodic, we may choose a
$W$-ergodic component $\mu$ of this limit satisfying
$q_*\mu=\operatorname{Haar}(\Gamma\backslash G)$.
\end{proof}

\subsection{From measures to equivariant maps}

The passage from invariant measures to equivariant maps is established in \cite{BFMS-real}*{Proposition~4.1}.

\begin{proposition}\label{prop:measure-map}
Let $\mu$ be as in Proposition~\ref{prop:invariant-measure}.
Then there exist a proper $k$-algebraic subgroup $\mathbf L<\mathbf H$ and a measurable
$\Gamma$-equivariant, $W$-invariant map
\[
\Psi:G\longrightarrow(\mathbf H/\mathbf L)(k).
\]
\end{proposition}

\begin{proof}[Sketch of proof]
Disintegrating $\mu$ along the fibers of the bundle projection map
\[
q:\Gamma\backslash \bigl(G\times\mathbb{P}(V)\bigr)\to\Gamma\backslash G
\]
yields a measurable $\Gamma$-equivariant, $W$-invariant map
$G\to\operatorname{Prob}(\mathbb{P}(V))$.
By tameness of the $\mathbf H(k)$-action and ergodicity
of $\Gamma\curvearrowright G/W$ (by Howe--Moore),
its essential image lies in a single $\mathbf H(k)$-orbit.
We identify this orbit with $\mathbf H(k)/\widetilde{L}$,
where $\widetilde{L}$ is the stabilizer of a representative
probability measure.

Metric ergodicity of $\Gamma\curvearrowright G/W$, together with the unboundedness of $\rho(\Gamma)$, rules
out compactness of $\widetilde{L}$. Since $\widetilde{L}$ is noncompact,
\cite{Zimmer1984}*{Proposition~3.2.15} implies that
$\mathbf L:=\overline{\widetilde{L}}^{\,\mathrm{Zar}}$
is a proper $k$-algebraic subgroup of $\mathbf H$.
Composing with the natural $\mathbf H(k)$-equivariant map $\mathbf H(k)/\widetilde{L}\to (\mathbf H/\mathbf L)(k)$
gives the desired $\Psi$.
\end{proof}

\subsection{Comparison with the \texorpdfstring{$P$}{P}-gate}
We now complete the proof of Proposition~\ref{prop:rich-gate}
by comparing the map $\Psi$ obtained in Proposition~\ref{prop:measure-map}
with the $P$-gate, following the arguments in
\cite{BFMS-real}*{\S4.3} and
\cite{BFMS-complex}*{proof of Proposition~5.1}.

\begin{proof}[Proof of Proposition~\ref{prop:rich-gate}]
    Let $P<G$ be a minimal parabolic subgroup with unipotent radical $U$, and let $(\mathbf J_P,\Phi_P,\tau_P)$ be a coset presentation of the $P$-gate, as in \S\ref{sec:AREA}. By Proposition~\ref{prop:measure-map}, there exist a noncompact connected almost simple subgroup $W<G$, a proper $k$-algebraic subgroup $\mathbf L<\mathbf H$, and a measurable $\Gamma$-equivariant, $W$-invariant map
    \[
    \Psi:G\longrightarrow(\mathbf H/\mathbf L)(k).
    \]

    Let $U'<W$ be a nontrivial one-parameter unipotent subgroup. By Borel--Tits \cite{Borel-Tits}*{Corollary~3.7}, $U'$ is contained in the unipotent radical of a minimal parabolic subgroup of $G$. After conjugating $P$, we may suppose that $U'<U$.

    In the real hyperbolic case, $U$ is isomorphic to the additive group $\R^{n-1}$, while in the complex hyperbolic case it is isomorphic to the real $(2n-1)$-dimensional Heisenberg group $\mathbb{H}_{2n-1}(\R)$; see \S\ref{sec:proof} for explicit parameterizations.

     Writing $Z=Z(U)$, the quotient $U/Z$ is abelian in either case, and we have
    \[
U'\trianglelefteq U'Z\trianglelefteq U\trianglelefteq P.
\]
By Corollary~\ref{cor:AREAchain}, $(\mathbf J_P,\Phi_P,\tau_P|_{U'})$ is also a $U'$-gate. Since $\Psi$ is $W$-invariant and $U'<W$, we may view $\Psi$ as a $U'$-algebraic representation that factors through $\Phi_P$. Moreover, since $\Psi$ is $U'$-invariant, it factors through the composition

\[
G \xrightarrow{\Phi_P} (\mathbf H/\mathbf J_P)(k)
\longrightarrow
\bigl(
  (\mathbf H/\mathbf J_P)/
  \overline{\tau_P(U')}^{\,\mathrm{Zar}}
\bigr)(k).
\]

Suppose for contradiction that
\[
\overline{\tau_P(U')}^{\,\mathrm{Zar}}
=
\overline{\tau_P(U)}^{\,\mathrm{Zar}}.
\]
Then the following diagram commutes almost everywhere:
\[
\xymatrix@C=4em@R=3em{
G \ar[r]^{\Phi_P} \ar[dd]_{\Psi}
  & (\mathbf H/\mathbf J_P)(k)
      \ar[d] \\
  & \bigl(
      (\mathbf H/\mathbf J_P)/
      \overline{\tau_P(U')}^{\,\mathrm{Zar}}
    \bigr)(k)
      \ar[dl]
      \ar[d]^{\cong} \\
(\mathbf H/\mathbf L)(k)
  & \bigl(
      (\mathbf H/\mathbf J_P)/
      \overline{\tau_P(U)}^{\,\mathrm{Zar}}
    \bigr)(k)
      \ar[l]
}
\]
By $U$-equivariance of $\Phi_P$, the induced map from $G$
to the bottom-right quotient is $U$-invariant, and hence
so is $\Psi$. Since $\langle W,U\rangle=G$, this implies $\Psi$ is an essentially constant $\Gamma$-equivariant map, i.e., $\rho(\Gamma)$ fixes a point of $(\mathbf H/\mathbf L)(k)$. This is impossible since $\rho(\Gamma)$ is Zariski dense in $\mathbf H$ and $\mathbf L<\mathbf H$ is a proper algebraic subgroup.

Since $U'<U$, we therefore have
\[
\overline{\tau_P(U')}^{\,\mathrm{Zar}}
\subsetneq
\overline{\tau_P(U)}^{\,\mathrm{Zar}}.
\]
Taking $U^*=U'$ gives \eqref{eq:rich-gate-inclusion}.
In particular, $\tau_P(U)\neq\{e\}$.
\end{proof}

\section{Proofs of Theorems~\ref{thm:main} and \ref{thm:mainAREA}}\label{sec:proof}
In this section we prove Theorem~\ref{thm:mainAREA}, our main technical result, and deduce Theorem~\ref{thm:main}. Throughout this section we freely use the notation, definitions, and results of Section~\ref{sec:AREA}. Before considering the $G = \mathrm{SO}_0(n,1)$ and $G = \mathrm{SU}(n,1)$ cases separately, we make some general observations about the $P$-gate $(\mathbf J_P,\Phi_P,\tau_P)$.

Let $\mathbf S$ be the Zariski closure in $\mathbf H$ of the preimage of $\tau_P(P)$ under the map $N_{\mathbf H}(\mathbf J_P)(\R)\to \left(N_{\mathbf H}(\mathbf J_P)/\mathbf J_P\right)(\R)$. Fix a minimal parabolic subgroup $\mathbf Q<\mathbf H$. By Bader--Furman \cite{BF-boundaries}*{Theorem~3(i)}, there exists an  essentially unique measurable $\Gamma$-equivariant boundary map
\[
\phi: G/P\to (\mathbf H/\mathbf Q)(\R).
\]
The pullback $g\mapsto\phi(gP)$ is a $P$-algebraic
representation with trivial right $P$-action, so it factors
through $\Phi_P$ by initiality. After conjugating the
$P$-gate and retaining the same notation, we may therefore
assume that
\[
    \mathbf S\leq\mathbf Q,\qquad
    \pi_{\mathbf J_P,\mathbf Q}\circ\Phi_P(g)=\phi(gP)
    \quad\text{for almost every }g\in G,
\]
where $\pi_{\mathbf J_P,\mathbf Q}(h\mathbf J_P)=h\mathbf Q$
is the natural projection.

Let $\Phi_A: G\to \left(\mathbf H/\mathbf J_A\right)(\R)$ be the gate corresponding to a maximal $\R$-split torus $A < P$. By Lemma~\ref{lem:AREAsubgrps}, after conjugating the
$A$-gate data, we may assume that
$\mathbf J_A\leq\mathbf J_P$ and that $\Phi_P$ factors
through $\Phi_A$ via the natural projection
$\pi_{\mathbf J_A,\mathbf J_P}$. Putting everything together, we have the following hierarchy of maps:

\[
\xymatrix@R=3em@C=4em{
G \ar[r]^{\Phi_A} \ar@{=}[d]
  & (\mathbf H/\mathbf J_A)(\R) \ar[d]^{\pi_{\mathbf J_A,\mathbf J_P}} \\
G \ar[r]^{\Phi_P} \ar[d]
  & (\mathbf H/\mathbf J_P)(\R) \ar[d]^{\pi_{\mathbf J_P,\mathbf Q}} \\
G/P \ar[r]^{\phi}
  & (\mathbf H/\mathbf Q)(\R)
}
\]
By Theorem~\ref{thm:AREAnormalizer}, we can further suppose that $\Phi_A$ is $N_G(A)$-equivariant with respect to a continuous homomorphism
\[
\tau_A: N_G(A)\to \left(N_{\mathbf H}(\mathbf J_A)/\mathbf J_A\right)(\R).
\]
Note that the normalizer $N_G(A)$ contains a Weyl element $\omega$ for $A$ (i.e., a generator for the Weyl group). We work directly with the real points of real algebraic groups and write
\[
H=\mathbf H(\R),\;\;
J_A=\mathbf J_A(\R),\;\;
J_P=\mathbf J_P(\R),\;\; S = \mathbf S(\R),\;\;Q=\mathbf Q(\R).
\]
We regard $\Phi_A$, $\Phi_P$, and $\phi$ as maps into $H/J_A$, $H/J_P$, and $H/Q$, respectively (see Remark~\ref{rem:realpts}). The following proposition relates the boundary map to the restriction of the equivariance homomorphism $\tau_P$ to the unipotent radical of $P$.

\begin{proposition}\label{prop:pseudoequiv}
Fix a non-trivial Weyl element $\omega\in N_G(A)$, and choose $\widetilde{\omega}\in N_H(J_A)$ representing $\tau_A(\omega)$. Let $\sigma: U\to N_H(J_P)$ be a measurable lift of $\tau_P|_U$, where $U$ is the unipotent radical of $P$. For almost every $g \in G$ and every $h\in H$ satisfying $\Phi_A(g) = hJ_A$, there exists a full-measure subset $U_g \subset U$ and a map $j_g: U_g\to J_P$ such that
\[
    \phi(gu\omega P) = h\sigma(u)j_g(u)\widetilde{\omega}Q\qquad\text{for all }u\in U_g.
\]
\end{proposition}
\begin{proof}
Define $G_0$ to be the set of $g\in G$ satisfying the following conditions:
\begin{enumerate}
    \item $\Phi_A(g\cdot n) = \Phi_A(g)\cdot \tau_A(n)$ for all $n\in N_G(A)$,
    \item $\Phi_P(g\cdot p) = \Phi_P(g)\cdot \tau_P(p)$ for all $p\in P$, and
    \item $\pi_{\mathbf J_A,\mathbf J_P}\circ \Phi_A(g) = \Phi_P(g)$.
\end{enumerate}
By definition of the gate maps $\Phi_A$ and $\Phi_P$, we know $G_0$ is a full-measure subset of $G$. Consider the intersection $G_1:=  G_0\cap (G_0\cdot \omega^{-1})$. For all $g\in G_1$ and $p\in P$, we have
\begin{align*}
    \Phi_P(g\omega p )&= \Phi_P(g\omega)\cdot \tau_P(p)\\
    &= \left[\pi_{\mathbf J_A,\mathbf J_P}\left(\Phi_A(g\omega)\right)\right]\cdot \tau_P(p)\\
    &= \left[\pi_{\mathbf J_A,\mathbf J_P}\left(\Phi_A(g)\cdot \tau_A(\omega)\right)\right]\cdot \tau_P(p).
\end{align*}
Descending to the boundary map $\phi$, this implies that if $\Phi_A(g) = hJ_A$, then $\phi(g\omega P) = h\tilde{\omega}Q$. Since $G_0$ is a full-measure subset of $G$, so is $G_1$. By Fubini, for almost every $x\in G/U$, almost all of the fiber $\pi_{G\to G/U}^{-1}(\{x\})$ belongs to $G_1$. Hence, for almost every $g\in G$, there exists a full-measure subset $U_g\subset U$ such that $gu\in G_1$ for all $u\in U_g$. By our calculation above, for $u\in U_g$, the boundary map value $\phi(gu\omega P)$ is determined by $\Phi_A(gu)$.

Now, fix such a $g \in G_1$ and write $\Phi_A(g) = hJ_A$. For any $u \in U_g$, since both $g$ and $gu$ belong to $G_1$, we have
\begin{align*}
    \pi_{\mathbf J_A,\mathbf J_P}\left(\Phi_A(gu)\right)&= \Phi_P(gu)\\
    &= \Phi_P(g)\cdot \tau_P(u)\\
    &= \left[\pi_{\mathbf J_A,\mathbf J_P}\left(\Phi_A(g)\right)\right]\cdot \tau_P(u).
\end{align*}
Thus there exists $j_g(u)\in J_P$ such that $\Phi_A(gu) = h\sigma(u)j_g(u)J_A$.
By our earlier observation that the boundary map value $\phi(gu\omega P)$ is determined by $\Phi_A(gu)$, we obtain

\[
    \phi(gu\omega P) = h\sigma(u)j_g(u)\widetilde{\omega}Q.
\]

\end{proof}

To analyze the restriction $\tau_P|_U$, we pass to the level of Lie algebras. Let $\mathfrak{u}_P$ and $\mathfrak{u}_Q$ denote the Lie algebras of the unipotent radicals of $P$ and $Q$, respectively.

\begin{proposition}\label{prop:unitouni}
    Let $\mathfrak{s} = \mathrm{Lie}(S)$ and $\mathfrak{j} = \mathrm{Lie}(J_P)$. There exists a subspace $V\subset \mathfrak{s}\cap \mathfrak{u}_Q$, with $V\cap\mathfrak{j} = \{0\}$, such that
    \[
    d\tau_P(\mathfrak{u}_P) = \left(V + \mathfrak{j}\right)/\mathfrak{j}.
    \]
    Moreover, $\tau_P|_U$ admits a smooth lift
    \[
    \sigma: U\to S\cap U_Q.
    \]
\end{proposition}
\begin{proof}
    Fix a Levi decomposition $Q = L_Q\ltimes U_Q$ and write $\mathfrak{l}_Q = \mathrm{Lie}(L_Q)$. Since $Q$ is a minimal parabolic, in the decomposition
    \[
    \mathfrak{l}_Q = [\mathfrak{l}_Q,\mathfrak{l}_Q]\oplus \mathfrak{z}(\mathfrak{l}_Q),
    \]
    the semisimple algebra $[\mathfrak{l}_Q,\mathfrak{l}_Q]$ is compact, and hence its Killing form $B$ is negative definite. Choose any positive definite inner product $b$ on
    $\mathfrak{z}(\mathfrak{l}_Q)$ and equip $\mathfrak{l}_Q$
    with the orthogonal direct sum inner product
    \[
        \langle\cdot,\cdot\rangle := (-B)\oplus b.
    \]
    This inner product is positive definite and
    $\mathrm{Ad}(L_Q)$-invariant.

    Let $\pi_Q: Q\to L_Q$ be the natural projection, and write
    \[
    \widetilde{\mathfrak{s}} = d\pi_Q(\mathfrak{s}),\qquad \widetilde{\mathfrak{j}}=d\pi_Q(\mathfrak{j}),\qquad \mathfrak{k} = \widetilde{\mathfrak{s}}/\widetilde{\mathfrak{j}}.
    \]
    Identifying $\mathfrak{k}$ with the orthogonal complement of $\widetilde{\mathfrak{j}}$ in $\widetilde{\mathfrak{s}}$, we equip $\mathfrak{k}$ with the restriction of $\langle\cdot,\cdot\rangle$. By invariance of the inner product, $\mathrm{ad}(Y)$ is skew-adjoint for each $Y\in\mathfrak{k}$.

    Consider the composition
    \[
    f: \mathrm{Lie}(P) \xrightarrow{d\tau_P} \mathfrak{s}/\mathfrak{j} \xrightarrow{} \mathfrak{k}.
    \]
    Let $a\in \mathrm{Lie}(A)\setminus \{0\}$. We can decompose $\mathfrak{u}_P$ into eigenspaces corresponding to nonzero real eigenvalues of $\mathrm{ad}(a)$, and if $[a,X] = \lambda X$, then
    \begin{align*}
        \lambda\lVert f(X)\rVert^2&= \langle f\left([a,X]\right),f(X)\rangle\\
        &= \langle[f(a),f(X)],f(X)\rangle\\
        &= 0.
    \end{align*}
    This last equality follows from $\mathrm{ad}(f(a))$ being skew-adjoint. Hence $f(\mathfrak{u}_P) = \{0\}$. Since
    \[
    \mathrm{ker}(\mathfrak{s}/\mathfrak{j}\to \mathfrak{k})= \left((\mathfrak{s}\cap \mathfrak{u}_Q)+\mathfrak{j}\right)/\mathfrak{j},
    \]
    there exists a linear subspace $V\subset \mathfrak{s}\cap\mathfrak{u}_Q$ that projects isomorphically to $d\tau_P(\mathfrak{u}_P)$. Let $T:\mathfrak{u}_P\to V$ be the corresponding linear lift. Finally, define
    \[
    \sigma: U\to S\cap U_Q,\qquad \sigma: u\mapsto \mathrm{exp}(T(\mathrm{log}(u))),
    \]
    which gives a smooth lift of $\tau_P|_U$.
\end{proof}

If $Q$ and $Q^{\widetilde{\omega}}$ are opposite parabolic
subgroups, then Proposition~\ref{prop:pseudoequiv} expresses
the boundary map in unipotent coordinates on translated open
Bruhat cells in both $G/P$ and $H/Q$:
\[
u\mapsto gu\omega P
\qquad\text{and}\qquad
v\mapsto hv\widetilde{\omega}Q,
\]
where $u\in U$, $v\in U_Q$, and $g,h$ are as in the proposition.

\begin{lemma}\label{lem:opp}
    With $\widetilde{\omega}$ as in Proposition~\ref{prop:pseudoequiv}, $Q$ and $Q^{\widetilde{\omega}}$ are opposite minimal parabolic subgroups of $H$.
\end{lemma}
\begin{proof}
    Write $X = H/Q$. Since the essential image of $\phi:G/P\to H/Q$ is $\Gamma$-invariant and $\rho(\Gamma) \subset H$ is Zariski dense, the essential image of $\phi$ is also Zariski dense. Let $\mathcal{O}$ denote the orbit $Q\tilde{\omega}Q\subset X$. By Proposition~\ref{prop:pseudoequiv}, the essential image of $\phi$ is contained in a translate of $\mathcal{O}$, so $\mathcal{O}\subset X$ is Zariski dense.

    Choose a minimal parabolic $Q^- < H$ opposite to $Q$. Minimal parabolics of $H$ are all conjugate to one another, so $Q^- = Q^{\gamma}$ for some $\gamma\in H$. Let $\Omega\subset X$ be the open Bruhat cell $Q\gamma Q$. Since $\mathcal{O}$ is Zariski dense in $X$, the intersection $\mathcal{O}\cap\Omega$ is non-empty, and hence $\mathcal{O} = \Omega$. We have the opposite parabolic isomorphism
    \[
    U_Q\xrightarrow{\sim} \Omega,\qquad u\mapsto u\gamma Q,
    \]
    so there exists $u\in U_Q$ with $\widetilde{\omega}Q = u\gamma Q$. Taking stabilizers yields $Q^{\widetilde{\omega}} = \left(Q^{\gamma}\right)^u$. Thus the pair $(Q,Q^{\widetilde{\omega}})$ is an $H$-conjugate of the opposite pair $(Q,Q^{\gamma})$, proving the claim.
\end{proof}
We want to study the structure imposed on the boundary map by
the $\tau_P$-term appearing in the parameterizations of
Proposition~\ref{prop:pseudoequiv}. To recover this structure from the boundary map, we need to show that changes in the $V$-coordinate cannot be absorbed by the $J_P$-term. The following lemma establishes the required coordinate-uniqueness.
\begin{lemma}\label{lem:Vinj}
    Let $V\subset \mathfrak{s}\cap\mathfrak{u}_Q$ be the linear subspace satisfying
    \[
    V\cap\mathfrak{j} = \{0\},\qquad d\tau_P(\mathfrak{u}_P) = \left(V+\mathfrak{j}\right)/\mathfrak{j},
    \]
    as in Proposition~\ref{prop:unitouni}. If
    \[
    \mathrm{exp}(v_1)j_1\widetilde{\omega}Q = \mathrm{exp}(v_2)j_2\widetilde{\omega}Q
    \]
    with $v_1,v_2\in V$ and $j_1,j_2\in J_P$, then $v_1=v_2$.
\end{lemma}
\begin{proof}
    Assume for contradiction there exist $v_1,v_2\in V$ and $j_1,j_2\in J_P$ such that $v_1\neq v_2$ and
    \begin{align}
        \mathrm{exp}(v_1)j_1\widetilde{\omega}Q = \mathrm{exp}(v_2)j_2\widetilde{\omega}Q.
        \label{eq:equal-cosets}
    \end{align}
    Write $u = \mathrm{exp}(-v_2)\mathrm{exp}(v_1)\in S\cap U_Q\subset N_H(J_P)\cap U_Q$. Rearranging terms in equation~\ref{eq:equal-cosets}, there exists $j\in J_P$ such that
    \[
    l = u\cdot j\in S\cap \left(Q\cap Q^{\widetilde{\omega}}\right).
    \]
    Since $Q$ and $Q^{\widetilde{\omega}}$ are opposite minimal parabolic subgroups, every element of $Q\cap Q^{\widetilde{\omega}}$ is semisimple. For the real algebraic quotient $\pi: S\to S/J_P$,
    \[
    \pi(l) = \pi(u).
    \]
    Algebraic homomorphisms preserve both semisimple and unipotent elements, so this common value must be the identity coset $eJ_P$. Since $\pi(u) = eJ_P$, we have
    \[
    \mathrm{exp}(d\pi(v_1)) = \pi(\mathrm{exp}(v_1)) = \pi(\mathrm{exp}(v_2)) = \mathrm{exp}(d\pi(v_2)).
    \]
    The exponential map of the unipotent group $\pi(S\cap U_Q)$ is injective, so
    \[
    v_1-v_2\in V\cap\mathrm{ker}(d\pi) = V\cap \mathfrak{j} = \{0\},
    \]
    contradicting our initial assumption.
\end{proof}
Before diving into our casework, we prove the straightforward direction of Theorem~\ref{thm:mainAREA}: if $\rho:\Gamma\to H$ extends to $G$, then $\tau_P(U)\neq \{e\}$.
\begin{proof}[Proof of Theorem~\ref{thm:mainAREA}: $\rho\text{ extends}\implies \tau_P(U)\neq \{e\}$]
    Let $\hat{\rho}:G\to H$ be a continuous homomorphism with $\hat{\rho}|_{\Gamma} = \rho$.
    Then
    \[
    \Psi(g) = \hat{\rho}(g)
    \]
    is a $P$-algebraic representation of $G$ into $H$, since
    \[
    \Psi(\gamma gp) = \rho(\gamma)\Psi(g)\hat{\rho}(p).
    \]
    By initiality of the $P$-gate, there exists an $H$-equivariant $\R$-morphism
    \[
    F:H/J_P\to H,\qquad \Psi = F\circ \Phi_P.
    \]
    If $F(eJ_P) = h$, then $H$-equivariance implies $jh = h$ for every $j\in J_P$. Hence $J_P = \{e\}$, and $F: H\to H$ is right translation by $h$. Comparing the two $P$-equivariance identities yields
    \[
    \tau_P(p) = \hat{\rho}(p)^h\qquad p\in P.
    \]
    Since $\rho$ is unbounded, $\hat{\rho}$ is nontrivial. Simplicity of $\mathfrak{g}$ implies $\mathrm{ker}(\hat{\rho})$ is discrete, so does not contain the nontrivial connected subgroup $U$. By the above relation, $\tau_P(U)\neq \{e\}$.
\end{proof}

It remains to show the reverse implication: if $\tau_P(U)\neq \{e\}$, then $\rho$ extends. We consider the $G = \mathrm{SO}_0(n,1)$ and $G = \mathrm{SU}(n,1)$ cases separately.
\subsection{Proof of Theorem~\ref{thm:mainAREA}: \texorpdfstring{$G = \mathrm{SO}_0(n,1)$}{G = SO0(n,1)}}

First we fix a convenient matrix representation of $G$. Let $h_0$ be the standard quadratic form of signature $(n,1)$ on $\R^{n+1}$ defined by
\[
h_0(x_1,\ldots, x_{n+1}) = \sum_{i=1}^n|x_i|^2 - |x_{n+1}|^2.
\]
Under the linear change of variables
\[
y_1 = \frac{1}{\sqrt{2}}(x_1 + x_{n+1}),\;\; y_2 = x_2, \;\ldots\;,\;\; y_n = x_n,\;\; y_{n+1} = \frac{1}{\sqrt{2}}(x_1 - x_{n+1})
\]
this form becomes
\[
h(y_1, \dots, y_{n+1}) = y_1 y_{n+1} + y_{n+1} y_1 + \sum_{i=2}^n |y_i|^2.
\]
Let $\mathbf G_0 = \mathrm{SO}(h)$ be its special orthogonal $\R$-algebraic group. For the remainder of this subsection we view $G$ as the connected component of the identity in $\mathbf G_0(\R)$. Let $o = (e_1 - e_{n+1})/\sqrt{2}$ and $K = \mathrm{Stab}_G(o)$.
One sees easily that $K\cong \mathrm{SO}_0(n)$ is a maximal compact subgroup of $G$, and we identify $K\backslash G$ with real hyperbolic $n$-space $\mathbb{H}^n$.

Let $P < G$ be the stabilizer of the $h$-isotropic line spanned by $e_1$. Because $G$ has real rank 1, all proper parabolic subgroups of $G$ are conjugate to $P$. The Langlands decomposition of $P$ is given by $P = MAU$, with
\begin{align*}
    M&= \left\{m_T = \left[\begin{array}{c|c|c}
        1 & 0 & 0\\
        \hline
        0& T & 0\\
        \hline
         0&  0&1
\end{array}\right]: T\in\mathrm{SO}(n-1)\right\},\\
A&= \left\{a_{\lambda} = \left[\begin{array}{c|c|c}
     \lambda& 0& 0  \\
     \hline
     0& I_{n-1}& 0\\
     \hline
     0& 0& \lambda^{-1}
\end{array}\right]: \lambda > 0\right\},\\
U&= \left\{u(v) = \left[\begin{array}{c|c|c}
     1& -v^T& -\frac{1}{2}\lVert v\rVert^2  \\
     \hline
     0& I_{n-1}& v\\
     \hline
     0& 0& 1
\end{array}\right]: v\in \R^{n-1}\right\}.\\
\end{align*}
Here $A$ is a maximal $\R$-split torus of $G$, $U$ is the unipotent radical of $P$, and $M$ is a compact reductive group that commutes with $A$. We identify the quotient $G/P$ with the ideal boundary of $\mathbb{H}^n$. Set
\[R = \mathrm{diag}(-1,1,\ldots, 1)\in \mathrm{O}(n-1),\qquad
\omega = \left[\begin{array}{c|c|c}
     0& 0& -1  \\
     \hline
     0& R& 0\\
     \hline
     -1& 0& 0
\end{array}\right].
\]
For $n\geq 2$, $\omega$ is an element of $K$ and satisfies
\[
\omega^2 = e,\qquad \omega a_{\lambda}\omega^{-1} = a_{\lambda^{-1}}.
\]
Thus $\omega\in N_K(A)$ represents the nontrivial Weyl element. By the Bruhat decomposition of $G$, we have
\[
G/P = \{eP\}\sqcup U\omega P,
\]
where
\[
\R^{n-1}\to U\omega P,\qquad v\mapsto u(v)\omega P,
\]
is a parameterization of the open Bruhat cell.

The Weyl element $\omega$ exchanges the boundary points
represented by $e_1$ and $e_{n+1}$. For $v\neq 0$, we have
\[
\omega u(v)e_{n+1}
=
\begin{pmatrix}
-1\\
Rv\\
\frac12\lVert v\rVert^2
\end{pmatrix}
=
\frac{\lVert v\rVert^2}{2}\,
u\!\left(\frac{2Rv}{\lVert v\rVert^2}\right)e_{n+1}.
\]
Thus, in the coordinates $v\mapsto u(v)\omega P$, its boundary
action is given by
\[
\iota(v)=\frac{2Rv}{\lVert v\rVert^2},\qquad v\neq 0,
\]
with $\iota(0)=\infty$ and $\iota(\infty)=0$. In the following proposition, we show that if $\tau_P(U)\neq \{e\}$, then the boundary map $\phi: G/P\to H/Q$ preserves the boundary inversion induced by $\omega$.

\vspace{2mm}

\noindent\textbf{Setup for Proposition~\ref{prop:SOboundary_inversion}:} We assume $\tau_P(U)\neq \{e\}$ and let $V\subset \mathfrak{s}\cap\mathfrak{u}_Q$ be the linear subspace satisfying
\[
V\cap \mathfrak{j} = \{0\},\qquad d\tau_P(\mathfrak{u}_P) = \left(V + \mathfrak{j}\right)/\mathfrak{j},
\]
as in Proposition~\ref{prop:unitouni}. The conjugation action of the Levi component $MA$ on $U$ is given by
\[
(m_Ta_\lambda)\,u(v)\,(m_Ta_\lambda)^{-1}
= u(\lambda Tv),
\]
where $T\in \mathrm{SO}(n-1)$ and $\lambda > 0$. This action is transitive on $U\setminus\{e\}$ when $n\geq 3$. When $n=2$, if $\ker(\tau_P)$ contains $u(v)\neq e$, it also
contains $u(-v)=u(v)^{-1}$, and conjugation by $A$ then gives
all of $U$. Hence, if $\mathrm{ker}(\tau_P)$ contains any nontrivial element of $U$, it must contain all of $U$. By our assumption $\tau_P(U)\neq \{e\}$, the restriction $\tau_P|_U$ is injective. Thus, $d\tau_P|_{\mathfrak{u}_P}$ is injective and we let $T:\R^{n-1}\to V$ be the linear isomorphism satisfying
\[
\mathrm{exp}(T(v)) = \sigma(u(v))\qquad \forall v\in \R^{n-1},
\]
where $\sigma: U\to S\cap U_Q$ is the smooth lift of $\tau_P|_U$ from Proposition~\ref{prop:unitouni}. We henceforth identify $V$ with $\R^{n-1}$ through $T$, and continue to write $u$ and $\iota$ for the corresponding maps on $V$.
Let $\widetilde{\omega}\in H$ be a representative of $\tau_A(\omega)$ and set
\[
X = H/Q,\qquad y_0 = \omega P,\qquad x_0 = \widetilde{\omega}Q.
\]

\begin{proposition}\label{prop:SOboundary_inversion}
Define the incidence set
\[
\mathcal{S}
:=
\left\{
(x,v)\in X\times(V\setminus\{0\})
\;\middle|\;
\begin{aligned}
    &\text{there exist }j,j'\in J_P\text{ such that}\\
    &x=\widetilde{\omega}\exp(v)j\cdot x_0
      =\exp(\iota(v))j'\cdot x_0
\end{aligned}
\right\}.
\]
Then
\begin{enumerate}
    \item the projection $\mathrm{pr}_V: \mathcal{S}\to V\setminus\{0\}$ is surjective;
    \item the analytic interior of the image of the projection $\mathrm{pr}_X:\mathcal{S}\to X$ is nonempty and hence Zariski dense in $X$.
\end{enumerate}
\end{proposition}

\begin{proof}
Let $v\in V\setminus \{0\}$. By Proposition~\ref{prop:pseudoequiv}, for almost every $g\in G$ and every $h\in H$ satisfying $\Phi_A(g) = hJ_A$, there exists a full-measure subset $U_g\subset U$ and a map $j_g: U_g\to J_P$ such that
\[
\phi(gu\cdot y_0) = h\sigma(u)j_g(u)\cdot x_0\qquad\text{for all }u\in U_g.
\]
We call such $g\in G$ \emph{generic}. Choose $g\in G$ satisfying the following conditions:
\begin{enumerate}
    \item $g,g\omega$ are both generic,
    \item $\Phi_A(g\omega) = \Phi_A(g)\cdot \tau_A(\omega)$,
    \item $u(v)\in U_{g\omega}$ and $u(\iota(v))\in U_g$.
\end{enumerate}
Comparing our two expressions for $\phi(g\omega u(v)\cdot y_0) = \phi(gu(\iota(v))\cdot y_0)$ yields
\[
h\widetilde{\omega}\sigma(u(v))j_{g\omega}(u(v))\cdot x_0 = h\sigma(u(\iota(v)))j_g(u(\iota(v)))\cdot x_0.
\]
Left-translating both sides by $h^{-1}$ gives precisely the relation defining $\mathcal{S}$, so $v\in \mathrm{pr}_V(\mathcal{S})$. This equality holds for all elements of the subset
\[
\{u(v): u(v)\in U_{g\omega}, u(\iota(v))\in U_g\}\subset U,
\]
which has full measure since $\iota$ is a diffeomorphism on $V\setminus \{0\}$. Thus,
\[
h^{-1}\phi(gu(\iota(v))\cdot y_0)\in \mathrm{pr}_X(\mathcal{S}),
\]
for almost every $v\in V\setminus \{0\}$. Since the essential image of $\phi$ is Zariski dense in $X$, so is $\mathrm{pr}_X(\mathcal{S})$.

Since the exponential map on $\mathfrak{u}_Q$ is polynomial and
$\iota$ is rational on $V\setminus\{0\}$, the Tarski--Seidenberg
theorem implies that both $\mathcal{S}$ and
$\mathrm{pr}_X(\mathcal{S})$ are semialgebraic. Finally, since $\mathrm{pr}_X(\mathcal{S})$ is semialgebraic and Zariski dense in $X$, its real analytic interior is nonempty \cite{DK-semialgebraic-II}*{Theorem~8.10}. By smoothness and (Zariski) irreducibility of $X$, the non-empty analytically open subset $\mathrm{Int}_X(\mathrm{pr}_X(\mathcal{S}))$ is Zariski dense.

\end{proof}

\begin{proof}[Proof of Theorem~\ref{thm:mainAREA}: $\tau_P(U)\neq \{e\}\implies \rho$ extends]
Let $J_P^0$ be the connected component of the identity in $J_P$. Define the $J_P^0$-orbit relation set
\[
\mathcal{E}_0 \coloneqq \overline{\{(x,j\cdot x): x\in X, j\in J_P^0\}}^{\,\mathrm{Zar}}\subset X\times X.
\]
Let $E$ be the stabilizer of $\mathcal{E}_0$ for the diagonal action of $H$ on $X\times X$. Note that
\[
J_P\leq S\leq N_H(J_P)\leq N_H(J_P^0)\leq E.
\]
We will show that $E = H$ and $J_P = \{e\}$ in a series of subclaims.

\vspace{2mm}
\noindent\textbf{Subclaim 1.}
\emph{$E$ contains $\tilde{\omega}$.}

\begin{proof}[Proof of the subclaim]
    \renewcommand{\qedsymbol}{$\triangle$}
    Let $B\coloneqq \mathrm{Int}_X(\mathrm{pr}_X(\mathcal{S}))$. By the previous proposition, $B$ is a Zariski dense, analytically open subset of $X$. By definition of $\mathcal{S}$, every element of $B$ has the form $\mathrm{exp}(u)j\cdot x_0$, where $u\in V\setminus\{0\}$ and $j\in J_P$. The coordinate map
    \[
    v: B\to V\setminus\{0\},\qquad b = \mathrm{exp}(u)j\cdot x_0\mapsto u
    \]
    is well-defined by Lemma~\ref{lem:Vinj}.
    Suppose $b_1,b_2\in B$ with $v(b_1) = v(b_2)$. By definition of $\mathcal{S}$, there exist $j_1,j_2\in J_P$ such that
    \[
    b_1 = \widetilde{\omega}\mathrm{exp}(\iota^{-1}(v^*))j_1\cdot x_0,\qquad b_2 = \widetilde{\omega}\mathrm{exp}(\iota^{-1}(v^*))j_2\cdot x_0,
    \]
    where $v^* = v(b_1) = v(b_2)$. Since $\mathrm{exp}(V)\subset N_H(J_P)$ and $\widetilde{\omega}^2\in J_A\subset J_P$, we have
    \[
    \widetilde{\omega}b_1\in J_P\cdot \widetilde{\omega}b_2.
    \]
    Choose a nonempty analytically open subset $B_0\subset B$ and an open, path-connected identity neighborhood $W\subset J_P^0$ such that $W\cdot B_0\subset B$. Fix $b_0\in B_0$ and $w\in W$. Choose a path $w_t$ in $W$ from $e$ to $w$. Then
    \[
    v(b_0) = v(w_t\cdot b_0),\qquad \widetilde{\omega}w_tb_0\in J_P\cdot \widetilde{\omega}b_0,
    \]
    for all $t$. The connected components of this $J_P$-orbit are $J_P^0$-orbits, so the continuous path $t\mapsto \widetilde{\omega}w_tb_0$, starting at $\widetilde{\omega}b_0$, stays in $J_P^0\cdot\widetilde{\omega}b_0$. Hence
     \[
    \widetilde{\omega}wb_0\in J_P^0\cdot\widetilde{\omega}b_0.
    \]

    The product $X\times \overline{J_P^0}^{\,\mathrm{Zar}}$ is smooth and irreducible, so the nonempty analytically open subset $B_0\times W$ is Zariski dense in $X\times \overline{J_P^0}^{\,\mathrm{Zar}}$. Hence,
    \[
    \overline{\{(b,w\cdot b): b\in B_0, w\in W\}}^{\,\mathrm{Zar}} = \mathcal{E}_0.
    \]
    We showed above that $\widetilde{\omega}$ translates the left side into $\mathcal{E}_0$, which implies $\widetilde{\omega}\mathcal{E}_0\subseteq \mathcal{E}_0$. Since $\widetilde{\omega}^2\in J_P\leq E$, we have
    \[
    \mathcal{E}_0 = \widetilde{\omega}^2\mathcal{E}_0\subseteq \widetilde{\omega}\mathcal{E}_0\subseteq \mathcal{E}_0,
    \]
    as desired.

\end{proof}

Set $L_Q = Q\cap Q^{\widetilde{\omega}}$ and
\[
\mathfrak{h} = \mathrm{Lie}(H),\qquad \mathfrak{q} = \mathrm{Lie}(Q),\qquad \mathfrak{l}_Q = \mathrm{Lie}(L_Q),\qquad \mathfrak{e} = \mathrm{Lie}(E).
\]

\vspace{2mm}
\noindent\textbf{Subclaim 2.}
\emph{$\mathfrak{h} = \mathfrak{e} + \mathfrak{l}_Q$.}
\begin{proof}[Proof of the subclaim]
\renewcommand{\qedsymbol}{$\triangle$}
    We have
    \[
    B\subset \{\mathrm{exp}(v)j\cdot \widetilde{\omega}Q: v\in V, j\in J_P\}\subset \left(E\cap Q\right)\cdot \widetilde{\omega}Q.
    \]
    Since $B$ is a nonempty analytically open subset of $X$, this $(E\cap Q)$-orbit is itself open by homogeneity. By the previous subclaim,
    \[
    E\cdot Q = E\cdot \widetilde{\omega}Q
    \]
    is also open. At the Lie algebra level, this implies
    \[
    \mathfrak{h} = (\mathfrak{e}\cap\mathfrak{q}) + \mathrm{Ad}(\widetilde{\omega})\mathfrak{q},\qquad \mathfrak{h} = \mathfrak{e} + \mathfrak{q}.
    \]
    Intersecting the first equation with $\mathfrak{q}$ yields
    \[
    \mathfrak{q} = (\mathfrak{e}\cap\mathfrak{q}) + \mathfrak{l}_Q,
    \]
    and plugging this into the second equation gives
    \[
    \mathfrak{h} = \mathfrak{e} + \mathfrak{l}_Q.
    \]
\end{proof}

By Lemma~\ref{lem:opp}, $Q$ and $Q^{\widetilde{\omega}}$ are opposite minimal parabolic subgroups, so we can write $L_Q = M_QA_Q$, where $A_Q$ is a maximal $\R$-split torus of $H$, and $M_Q$ is a compact reductive group that commutes with $A_Q$.

\vspace{2mm}
\noindent\textbf{Subclaim 3.}
\emph{$\mathrm{dim}(E\cap A_Q) > 0$.}
\begin{proof}[Proof of the subclaim]
\renewcommand{\qedsymbol}{$\triangle$}
    Let $X\in \mathrm{Lie}(A)\setminus \{0\}$ and $Y\in \mathrm{Lie}(N_H(J_A))$ such that
    \[
    d\pi(Y) = d\tau_A(X),
    \]
    where $\pi: N_H(J_A)\to N_H(J_A)/J_A$ is the natural projection. Consider the one-parameter subgroup $\{c_t = \mathrm{exp}(tY): t\in \R\}$, which satisfies
    \[
    \pi(c_t) = \tau_A(\mathrm{exp}(tX))\qquad \forall t\in\R.
    \]
    Since $\omega$ normalizes $A$,
    \[
    \{c_t\}\subset L_Q\cap N_H(J_P)\subseteq L_Q\cap E.
    \]
    Define
    \[
    C\coloneqq  \overline{\{c_t: t\in \R\}}^{\,\mathrm{Zar}}\subset L_Q\cap E.
    \]
    Assume for contradiction that $C\cap A_Q$ is finite. Let $D$ be the algebraic projection of $C$ to the compact quotient $L_Q/A_Q$ and consider the restricted projection map
    \[
    f: C\to D.
    \]
    Since $f$ is an algebraic homomorphism onto $D$ with finite kernel, it is finite and hence proper. Since $D$ is compact, $C$ is compact. The one-parameter subgroup $\{c_t: t\in \R\}$ is a continuous homomorphic lift of $\tau_P(A)$, so acts via unbounded dilations on
    \[
    W\coloneqq d\tau_P(\mathfrak{u}_P)\neq \{0\}.
    \]
    However, since $C$ is compact, its image in $\mathrm{GL}(W)$ under the adjoint representation is compact. This is a contradiction, so $C\cap A_Q$ is not finite and we must have
    \[
    0 < \mathrm{dim}(C\cap A_Q)\leq \mathrm{dim}(E\cap A_Q).
    \]
\end{proof}

Next we combine Subclaims~2 and 3 to show that $\mathfrak{e}$ contains a nonzero ideal of $\mathfrak{h}$. By simplicity of $\mathfrak{h}$, it follows that $\mathfrak{e} = \mathfrak{h}$.

\vspace{2mm}
\noindent\textbf{Subclaim 4.}
\emph{$E = H$.}
\begin{proof}[Proof of the subclaim]
\renewcommand{\qedsymbol}{$\triangle$}
    By the previous subclaim, there exists a nonzero $X\in \mathfrak{e}\cap \mathrm{Lie}(A_Q)$. We can decompose $\mathfrak{h}$ as a sum of the eigenspaces of $\mathrm{ad}(X)$:
    \[
    \mathfrak{h} = \bigoplus_{\lambda}\mathfrak{h}_{\lambda}.
    \]
    Since $\mathfrak{h}$ is semisimple and $X\neq 0$, there exists $\lambda\neq 0$ such that $\mathfrak{h}_{\lambda}\neq \{0\}$. Define $\mathfrak{i}\coloneqq \langle \mathfrak{h}_{\lambda}: \lambda\neq 0\rangle_{\mathrm{Lie}}$. By the Jacobi identity,
    \[
    [\mathfrak{h}_0,\mathfrak{h}_{\lambda}] \subset \mathfrak{h}_{\lambda}\qquad\forall \lambda,
    \]
    so $\mathfrak{i}$ is a nonzero ideal of $\mathfrak{h}$. By Subclaim~2, $\mathfrak{h} = \mathfrak{e} + \mathfrak{l}_Q$. Since $A_Q$ is central in $L_Q$, we have $[X,\mathfrak{l}_Q] = 0$ and
    \[
    \bigoplus_{\lambda\neq 0}\mathfrak{h}_{\lambda} = [X,\mathfrak{h}] = [X,\mathfrak{e}]\subseteq\mathfrak{e}.
    \]
    Since $\mathbf H$ is $\R$-almost simple, $\mathfrak{h}$ is simple and
    \[
    \mathfrak{h} = \mathfrak{i}\subseteq \mathfrak{e}\subseteq \mathfrak{h}.
    \]
    Finally, since $E$ is algebraic and $\mathbf H$ is connected, $\mathfrak{e} = \mathfrak{h}$ implies $E = H$.

\end{proof}

We are now ready to show that $J_P = \{e\}$ and finish this case of Theorem~\ref{thm:mainAREA}. Consider the action of $H$ on the second factor of $X\times X$:
\[
h\cdot (x,y) = (x,hy).
\]
Let $K$ be the algebraic stabilizer of $\mathcal{E}_0$ in $H$ for this action. Note that $J_P^0\subseteq K$. For $s\in E$ and $k\in K$, we have
\[
\mathcal{E}_0 = \delta_sk\delta_s^{-1}\cdot\mathcal{E}_0 = k^s\cdot\mathcal{E}_0,
\]
where $\delta_s$ is diagonal translation by $s$. Hence $K$ is a normal algebraic subgroup of $E = H$ and must either be trivial or all of $H$.

Suppose for contradiction that $K = H$. This implies $\mathcal{E}_0 = X\times X$. Set $r = \mathrm{dim}(J_P^0\cdot x_0)$. Since $S$ normalizes $J_P^0$, every element of the Zariski dense set
\[
\{\mathrm{exp}(v)j\cdot x_0: v\in V,j\in J_P\}\subset X
\]
has $J_P^0$-orbit dimension $r$. Hence $r$ is the generic $J_P^0$-orbit dimension in $X$, and
\[
\mathrm{dim}(\mathcal{E}_0) = \mathrm{dim}(X) + r.
\]
Since $\mathcal{E}_0 = X\times X$, we have $r = \mathrm{dim}(X)$ and the orbit $J_P^0\cdot x_0$ must be analytically open in $X$. Thus, for sufficiently small $v\in V\setminus \{0\}$,
\[
\mathrm{exp}(v)\cdot x_0 = j\cdot x_0\qquad\text{for some }j\in J_P^0,
\]
contradicting Lemma~\ref{lem:Vinj}. Hence $J_P^0\leq K = \{e\}$.

Since $J_P$ is real algebraic, $J_P/J_P^0$ is finite. Since $J_P^0$ is trivial, $J_P$ is finite, and the dense orbit $\{\mathrm{exp}(v)j\cdot x_0: v\in V, j\in J_P\}$ has the same dimension as $\{\mathrm{exp}(v)\cdot x_0: v\in V\}$. Therefore
\[
\mathrm{dim}(U_Q) = \mathrm{dim}(X) = \mathrm{dim}(V),
\]
which implies $\mathfrak{u}_Q = V$ and $U_Q\leq N_H(J_P)$. For every $j\in J_P$, we have
\[
j\cdot x_0\in Q\cdot x_0 = U_Q \cdot x_0 = \mathrm{exp}(V)\cdot x_0.
\]
By Lemma~\ref{lem:Vinj}, if $j\cdot x_0 = \mathrm{exp}(v_j)\cdot x_0$ for some $v_j\in V$, then $v_j = 0$. Hence $J_P\subset Q\cap Q^{\widetilde{\omega}}$. Since $U_Q$ is connected, $U_Q$ actually centralizes $J_P$, which forces $J_P$ into the kernel of the $H$-action on $X$: for every $u\in U_Q$,
\[
j\cdot (ux_0) = u\cdot (jx_0) = ux_0.
\]
Thus $J_P$ fixes the open Bruhat cell pointwise, and hence all of $X$ by algebraicity. By adjointness and $\R$-almost simplicity of $\mathbf H$, the kernel of the $H$-action on $X$ is trivial, and we are done by Proposition~\ref{prop:JTrivial}.

\end{proof}

\subsection{Proof of Theorem~\ref{thm:mainAREA}: \texorpdfstring{$G = \mathrm{SU}(n,1)$}{G = SU(n,1)}}
As in the previous case, we begin by fixing a matrix representation of $G$. Let $h$ be the hermitian form
\[
h(y_1, \dots, y_{n+1}) = y_1 \overline{y}_{n+1} + y_{n+1} \overline{y}_1 + \sum_{i=2}^n |y_i|^2,
\]
on $\C^{n+1}$. Hereafter, we view $G$ as the subgroup of $\mathrm{SL}_{n+1}(\C)$ preserving $h$. Let $K < G$ be the stabilizer of the negative-definite complex line spanned by $e_1 - e_{n+1}$. Then $K$ is a maximal compact subgroup of $G$ and
\[
K\cong \mathrm{S}(\mathrm{U}(n)\times\mathrm{U}(1))\simeq \mathrm{U}(n).
\]
We identify $K\backslash G$ with complex hyperbolic $n$-space $\mathbb{CH}^n$, realized as the space of negative-definite complex lines in $\C^{n+1}$.

Let $P < G$ be the stabilizer of the isotropic line spanned by $e_1$. As noted in the previous case, all proper parabolic subgroups of $G$ are conjugate to $P$. The Langlands decomposition of $P$ is given by $P = MAU$, with

\begin{align*}
    M &= \left\{
m_{\theta,T} =
\left[\begin{array}{c|c|c}
    \theta & 0 & 0\\
    \hline
    0 & T & 0\\
    \hline
    0 & 0 & \theta
\end{array}\right]
:
\begin{gathered}
    \theta\in\mathrm{U}(1),\\
    T\in\mathrm{U}(n-1),\\
    \theta^2 = \det(T)^{-1}
\end{gathered}
\right\},\\
A&= \left\{a_{\lambda} = \left[\begin{array}{c|c|c}
     \lambda& 0& 0  \\
     \hline
     0& I_{n-1}& 0\\
     \hline
     0& 0& \lambda^{-1}
\end{array}\right]: \lambda\in\R^{\ast}\right\},\\
U&= \left\{u(v,b) = \left[\begin{array}{c|c|c}
     1& -v^*& -\frac{1}{2}\lVert v\rVert^2+ib  \\
     \hline
     0& I_{n-1}& v\\
     \hline
     0& 0& 1
\end{array}\right]: v\in \C^{n-1}, b\in \R\right\}.\\
\end{align*}

Let $Z$ and $C$ denote the centers of $U$ and $G$, respectively. In the above coordinates,
\[
Z = \{u(0,b): b\in\R\},
\qquad
C = \{\zeta I_{n+1}: \zeta\in\C,\ \zeta^{n+1}=1\}.
\]
We will use the following description of the normal subgroups
of $P$, which Bader--Fisher--Miller--Stover
observed in \cite{BFMS-complex}*{Lemma~2.9}.

\begin{lemma}\label{lem:SU-normal-subgroups}
Let $N\trianglelefteq P$ be a normal subgroup. Then either
$U\leq N$ or $N\leq CZ$.
\end{lemma}
\begin{proof}
    We identify $U/Z$ with $(\C^{n-1}, +)$ by the map $u(v,b)\mapsto v$. Under this identification, the conjugation action of $m_{\theta, T}a_{\lambda}\in MA$ is given by
    \[
    v\mapsto\lambda\theta^{-1}Tv.
    \]
    Thus $MA$ acts transitively on $\left(U/Z\right)\setminus\{0\}$ and the kernel of the conjugation action of $P$ on $U/Z$ is $CU$.

    Set $D = N\cap U$ and suppose $D\not\subseteq Z$. Since $MA$ normalizes $D$ and $MA$ acts transitively on $\left(U/Z\right)\setminus\{0\}$, we have $DZ = U$. Since $Z$ is central in $U$,
    \[
    Z = [U,U] = [DZ, DZ] = [D,D]\leq D,
    \]
    and hence $D = U$.

    Now suppose $D\leq Z$. Then
    \[
    [N,U]\leq N\cap U\leq Z,
    \]
    which implies $N$ acts trivially on $U/Z$ via conjugation, so $N\leq CU$. Let $cu\in N$, with $c\in C$ and $u\in U$. If $c$ has order $m$, then
    \[
    u^m = (cu)^m\in N\cap U\leq Z.
    \]
    Since $U/Z$ is torsion-free, this implies $u\in Z$, and hence $N\leq CZ$.
\end{proof}
We identify the quotient $G/P$ with the ideal boundary of $\mathbb{CH}^n$. As before, we set
\[
R = \mathrm{diag}(-1,1,\ldots, 1)\in\mathrm{O}(n-1),\qquad
\omega = \left[\begin{array}{c|c|c}
     0& 0& -1  \\
     \hline
     0& R& 0\\
     \hline
     -1& 0& 0
\end{array}\right],
\]
where $\omega\in N_K(A)$ represents the nontrivial Weyl element. The Bruhat decomposition identifies $G/P$ with
$(\C^{n-1}\times\R)\cup\{\infty\}$ via
\[
(v,b)\mapsto u(v,b)\omega P,\qquad \infty=eP.
\]
In these coordinates, the boundary action of $\omega$ is
the involution
\[
\iota(v,b)=
\left(
\frac{2Rv}{\lVert v\rVert^2-2ib},
-\frac{4b}{\lVert v\rVert^4+4b^2}
\right),
\qquad (v,b)\neq(0,0),
\]
with $\iota(0,0)=\infty$ and $\iota(\infty)=(0,0)$.

\vspace{2mm}

\noindent\textbf{Setup for Proposition~\ref{prop:SUboundary_inversion}:} By Proposition~\ref{prop:unitouni}, there exists a subspace $V\subseteq \mathfrak{s}\cap\mathfrak{u}_Q$ satisfying
\[
V\cap \mathfrak{j} = \{0\},\qquad d\tau_P(\mathfrak{u}_P) = (V+\mathfrak{j})/\mathfrak{j},
\]
and a surjective $\R$-linear lift $T: \C^{n-1}\oplus \R\to V$ such that
\[
\sigma(u(v,b)) = \mathrm{exp}(T(v,b)).
\]
Suppose that $\tau_P(U)\neq \{e\}$. By Lemma~\ref{lem:SU-normal-subgroups}, the kernel of $\tau_P|_U$ must be contained in the center $Z$, and $\ker T\subseteq \{0\}\oplus \R$.

Let $\widetilde{\omega}\in H$ be a representative of $\tau_A(\omega)$ and set
\[
X = H/Q,\qquad y_0 = \omega P,\qquad x_0 = \widetilde{\omega}Q.
\]
\begin{proposition}\label{prop:SUboundary_inversion}
    Define the incidence set
\[
\mathcal{S}
:=
\left\{
\begin{aligned}
    &(x,v)\in X\times(\smash[t]{\C^{n-1}}\setminus\{0\})
      \mid \text{there exist }b\in\R, j, j'\in J_P\\
    &\text{such that }x=\widetilde{\omega}\exp(T(v,b))j\cdot x_0
      =\exp(T(\iota(v,b)))j'\cdot x_0
\end{aligned}
\right\}.
\]
Then
\begin{enumerate}
    \item $\mathcal{S}$ projects surjectively onto $\C^{n-1}\setminus\{0\}$;
    \item the analytic interior of the image of the projection $\mathrm{pr}_X:\mathcal{S}\to X$ is nonempty and hence Zariski dense in $X$.
\end{enumerate}
\end{proposition}
\begin{proof}
    The proof is the same as that of Proposition~\ref{prop:SOboundary_inversion}, using the Bruhat coordinates and inversion above.
\end{proof}

If $\tau_P|_U$ is injective, then
\[
\iota_V = T\circ\iota\circ T^{-1}
\]
is a well-defined rational inversion on $V\setminus\{0\}$. The initial $V$-coordinate therefore determines the inverted $V$-coordinate, which is precisely the input we used in the $G = \mathrm{SO}_0(n,1)$ case to show that $\widetilde{\omega}$ preserves the $J_P^0$-relation set. The argument of the $G = \mathrm{SO}_0(n,1)$ case therefore gives $J_P = \{e\}$, and hence $\rho$ extends to $G$.

Note that if $\ker(\tau_P|_U)\cap Z\neq \{e\}$, then it must be all of $Z$ since it is $A$-invariant and $A$ acts on $Z$ by all positive dilations.

\begin{proof}[Proof of Theorem~\ref{thm:mainAREA}: $\tau_P(U)\neq \{e\}\implies \rho$ extends]
    By the preceding remarks, we may suppose without loss of generality that
    \[
    Z\leq \ker\tau_P\leq CZ.
    \]
    Since $\ker(\tau_P|_M)\subseteq C$, the compact connected group $\tau_P(M)$ has positive dimension. Moreover, since the map $S\to S/J_P$ is real algebraic, there exists a compact subgroup $\widetilde{M}\leq S$ mapping onto $\tau_P(M)$ (cf. \cite{BFMS-complex}*{proof of Proposition~3.4}).

    If $H$ is $\R$-split, the minimal parabolic subgroup $Q$ contains no positive-dimensional compact subgroup. Since $\widetilde{M}\leq S\leq Q$, this is a contradiction, which completes the split case. It remains to consider the case $\rank_\R(H) = 1$.

    Assume now that $\rank_\R(H) = 1$. In this case, our strategy is to exploit the tension between the inversion relation inherited from $G/P$ through the boundary map $\phi$ and the ambient rank-one geometry governing the action of $\widetilde{\omega}$ on $H/Q$.

    As in the real case, we set
    \[
    L_Q = Q\cap Q^{\widetilde{\omega}} = M_QA_Q,
    \]
    where $A_Q$ is a maximal $\R$-split torus of $H$, and $M_Q$ is a compact reductive group that commutes with $A_Q$.

    \vspace{2mm}
\noindent\textbf{Subclaim 1.}
\emph{$[\mathfrak{u}_Q,\mathfrak{u}_Q]\subseteq \mathfrak{j}\cap\mathfrak{u}_Q$.}
\begin{proof}[Proof of the subclaim]
\renewcommand{\qedsymbol}{$\triangle$}

    The lifting and compactness argument from Subclaim~3 in the real hyperbolic case, applied inside $S\cap L_Q$, gives $\dim(S\cap A_Q) > 0$. Since $A_Q$ is one-dimensional, we have
    \[
    A_Q\leq S\leq N_H(J_P).
    \]
    Let $a\in\mathrm{Lie}(A_Q)\setminus\{0\}$. Since $A_Q$ normalizes $J_P$, $\mathfrak{j}=\operatorname{Lie}(J_P)$ is $\mathrm{ad}(a)$-invariant and decomposes into its intersections with the eigenspaces. Hence
    \[
    \mathfrak{j} = (\mathfrak{j}\cap\mathfrak{l}_Q)\oplus(\mathfrak{j}\cap\mathfrak{u}_Q).
    \]
    By Proposition~\ref{prop:SUboundary_inversion}, $\exp(V)J_P\cdot x_0$ contains a nonempty analytically open subset of $X$, which implies
    \[
    \dim\mathfrak{u}_Q = \dim X \leq \dim V + \dim(\mathfrak{j}\cap\mathfrak{u}_Q)\leq \dim\mathfrak{u}_Q.
    \]
    Therefore
    \[
    \mathfrak{u}_Q = V\oplus (\mathfrak{j}\cap\mathfrak{u}_Q).
    \]
    Since $(V + \mathfrak{j})/\mathfrak{j} = d\tau_P(\mathfrak{u}_P)$ is an abelian Lie algebra, we have $[V,V]\subseteq \mathfrak{j}$. Together with $\mathfrak{j}\lhd\mathfrak{s}$ and the preceding decomposition, this gives
    \[
    [\mathfrak{u}_Q,\mathfrak{u}_Q]\subseteq \mathfrak{j}\cap\mathfrak{u}_Q.
    \]
\end{proof}

    We observed in the previous subclaim that
\[
\mathfrak{u}_Q = V\oplus (\mathfrak{j}\cap \mathfrak{u}_Q).
\]
There is already a natural decomposition of $\mathfrak{u}_Q$ into root subspaces
\[
\mathfrak{u}_Q = \mathfrak{h}_{\alpha}\oplus\mathfrak{h}_{2\alpha},
\]
where $\alpha$ is the positive indivisible root relative to $A_Q$, and $\mathfrak{h}_{2\alpha} = \{0\}$ if $U_Q$ is abelian. When $U_Q$ is nonabelian, we call $\mathfrak{h}_{\alpha}$ and $\mathfrak{h}_{2\alpha}$ the horizontal and central layers of $\mathfrak{u}_Q$, respectively. We describe the boundary action of $\widetilde{\omega}$ on $H/Q$
in these coordinates, generalizing the computation preceding
Proposition~\ref{prop:SUboundary_inversion};
see \cite{CDKR1991}*{Section~3} for further details.

For $\xi\in\mathfrak{h}_\alpha$ and
$\zeta\in\mathfrak{h}_{2\alpha}$, not both zero, and $x_0 = \widetilde{\omega}Q\in H/Q$, write
\[
\widetilde{\omega}\cdot\exp(\xi+\zeta)\cdot x_0
=
\exp(\xi'+\zeta')\cdot x_0,
\]
where $\xi'\in\mathfrak{h}_\alpha$ and
$\zeta'\in\mathfrak{h}_{2\alpha}$ depend rationally on
$(\xi,\zeta)$. In the nonabelian case, we use the following consequences of the inversion formula
in \cite{CDKR1991}*{Lemma~3.3}, allowing for composition with
an element of $L_Q$. There exist a positive-definite quadratic
form $r$ on $\mathfrak{h}_\alpha$ and
$C_\alpha\in\mathrm{GL}(\mathfrak{h}_\alpha)$ such that
\begin{equation}\label{eq:horizontal-inversion}
\xi'(\xi,0)=\frac{C_\alpha\xi}{r(\xi)},\qquad
\zeta'(\xi,0)=0,
\qquad \xi\neq0.
\end{equation}
Moreover, for every fixed $\xi\neq0$,
\begin{equation}\label{eq:inversion-span}
\dim_{\R}\mathrm{span}_{\R}
\{\xi'(\xi,\zeta):\zeta\in\mathfrak{h}_{2\alpha}\}
=
1+\dim_{\R}\mathfrak{h}_{2\alpha}.
\end{equation}
When $U_Q$ is abelian, $H$ is locally isomorphic to $\mathrm{SO}_0(m,1)$ for some $m\geq 2$, and these statements follow from our
earlier real hyperbolic inversion calculation.

Next, we use the inversion relation from
Proposition~\ref{prop:SUboundary_inversion} to show that
the inclusion obtained in the previous subclaim is an equality.

\vspace{2mm}
\noindent\textbf{Subclaim 2.}
\emph{$\mathfrak{j}\cap \mathfrak{u}_Q = [\mathfrak{u}_Q,\mathfrak{u}_Q]$.}
\begin{proof}[Proof of the subclaim]
\renewcommand{\qedsymbol}{$\triangle$}

Recall from the setup for Proposition~\ref{prop:SUboundary_inversion} that $T:\C^{n-1}\oplus\R\to V$ is a surjective $\R$-linear map satisfying
\[
\sigma(u(v,b))=\exp(T(v,b)),
\]
where $\sigma:U\to S\cap U_Q$ is the smooth lift of $\tau_P|_U$ defined in Proposition~\ref{prop:unitouni}.

Define the $\R$-linear map
\[
q:\mathfrak{u}_Q\to \C^{n-1},\qquad q(T(v,0)) = v,\qquad \ker q=\mathfrak{j}\cap\mathfrak{u}_Q.
\]
Note that $\mathfrak{h}_{2\alpha} = [\mathfrak{u}_Q,\mathfrak{u}_Q]$ is contained in the kernel of $q$, so the restriction of $q$ to $\mathfrak{h}_\alpha$ is surjective. We will show that this restriction is also injective.

For $\xi\in\mathfrak{h}_\alpha$, $\zeta\in\mathfrak{h}_{2\alpha}$,
$v\in\C^{n-1}$, and $j\in J_P$, Lemma~\ref{lem:Vinj} gives
\[
\exp(\xi+\zeta)\cdot x_0
=
\exp(T(v,0))j\cdot x_0
\quad\Longrightarrow\quad
q\xi=v.
\]
As in the above discussion, $(\xi',\zeta')$ denotes the Bruhat coordinates of
$\widetilde{\omega}\cdot\exp(\xi+\zeta)\cdot x_0$. By Proposition~\ref{prop:SUboundary_inversion}, on a Zariski dense set of inputs $(\xi, \zeta)$, we have
\[
q\xi = v,\qquad q\xi' = \frac{2Rv}{\lVert v\rVert^2 - 2ib}
\]
for some $v\neq 0$ and $b\in \R$. Using the standard real inner product on $\C^{n-1}$, $q\xi$ and $q\xi'$ satisfy the $\R$-rational relation
\begin{equation}\label{eq:rational-relation}
\lVert q\xi\rVert^2\lVert q\xi'\rVert^2 = 2\langle Rq\xi,q\xi'\rangle.
\end{equation}
By Zariski density, \eqref{eq:rational-relation} holds
as an identity of real rational functions on $\mathfrak{u}_Q$.

Setting $\zeta = 0$, \eqref{eq:horizontal-inversion} gives
\[
\xi' = \frac{C_\alpha\xi}{r(\xi)},\qquad \zeta' = 0.
\]
Consider the linear composition $D\coloneqq q\circ C_\alpha$. Plugging $q\xi' = \frac{D\xi}{r(\xi)}$ into \eqref{eq:rational-relation} and clearing denominators yields the polynomial identity
\begin{equation}\label{eq:polynomial-identity}
\lVert q\xi\rVert^2\lVert D\xi\rVert^2
=
2r(\xi)\langle Rq\xi,D\xi\rangle.
\end{equation}

Since $\mathfrak{h}_{2\alpha}\subseteq \mathfrak{j}\cap\mathfrak{u}_Q$, $V$ projects injectively into $\mathfrak{h}_\alpha$ and
\[
\dim_\R\mathfrak{h}_\alpha\geq \dim_\R V = 2(n-1)\geq 2.
\]
Hence the positive-definite quadratic form $r$ is irreducible over $\R$. By \eqref{eq:polynomial-identity}, $r$ divides one of the quadratic polynomials
\[
\lVert q\xi\rVert^2,\qquad \lVert D\xi\rVert^2.
\]
In either case, since $C_\alpha$ is invertible, $q|_{\mathfrak{h}_\alpha}$ is injective. Therefore
\[
\mathfrak{j}\cap\mathfrak{u}_Q = \ker q= \mathfrak{h}_{2\alpha} = [\mathfrak{u}_Q,\mathfrak{u}_Q].
\]

\end{proof}

If $U_Q$ is abelian, then $\mathfrak{h}_{2\alpha} = \{0\}$, and our previous two subclaims give
\[\mathfrak{j}\cap\mathfrak{u}_Q = \{0\},\qquad \mathfrak{u}_Q = V.
\]
Thus, $U_Q\cap J_P = \{e\}$ and $U_Q$ normalizes $J_P$. As in the real hyperbolic case, this implies $J_P = \{e\}$, and we are done by Proposition~\ref{prop:JTrivial}. Henceforth we assume that $U_Q$ is nonabelian, i.e., $\mathfrak{h}_{2\alpha}\neq \{0\}$.

The isomorphism $q|_{\mathfrak{h}_\alpha}$ in Subclaim~2 allows us to combine
\eqref{eq:inversion-span} with the boundary inversion relation
to determine the isomorphism type of $H$ and identify $J_P$.

\vspace{2mm}
\noindent\textbf{Subclaim 3.}
\emph{$H\cong\mathrm{PU}(n,1)$ and $J_P=Z(U_Q)$.}
\begin{proof}[Proof of the subclaim]
\renewcommand{\qedsymbol}{$\triangle$}
We continue to write
\[
\widetilde{\omega}\cdot\exp(\xi + \zeta)\cdot x_0 = \exp(\xi' + \zeta')\cdot x_0,\qquad (\xi,\zeta)\neq (0,0),
\]
for the $\widetilde{\omega}$ action on $H/Q$ in horizontal and vertical coordinates. On a Zariski dense set of inputs $(\xi,\zeta)$, we have
\[
q\xi = v,\qquad q\xi' = \frac{2Rv}{\lVert v\rVert^2 - 2ib},
\]
for some $v\neq 0$ and $b\in \R$. In particular, we have
\begin{equation}\label{eq:complex-collinearity}
q\xi'\in \C\cdot Rq\xi,
\end{equation}
on a Zariski dense subset of the open Bruhat cell in $H/Q$. Since the inverted horizontal coordinate  function $\xi' = \xi'(\xi,\zeta)$ is rational, and complex collinearity is a real algebraic condition, \eqref{eq:complex-collinearity} holds for all $\xi\neq 0$. Fix $\xi\neq 0$. Combining \eqref{eq:inversion-span} and \eqref{eq:complex-collinearity} gives
\[
1 + \dim_\R\mathfrak{h}_{2\alpha}= \dim_\R\mathrm{span}_\R\{q\xi'(\xi,\zeta): \zeta\in\mathfrak{h}_{2\alpha}\}\leq 2,
\]
so $\dim_\R\mathfrak{h}_{2\alpha} = 1$. Since $\dim_\R\mathfrak{h}_{2\alpha}=1$ and
$\dim_\R\mathfrak{h}_\alpha=2(n-1)$, the classification of
real rank-one simple Lie algebras implies that $H$ is locally
isomorphic to $\mathrm{PU}(n,1)$. Since $\mathbf H$ is adjoint, it follows that $H\cong \mathrm{PU}(n,1)$.

To show that $J_P = Z(U_Q)$, first note that
\[
[J_P,U_Q]\subseteq J_P\cap U_Q = Z(U_Q),
\]
so $J_P$ is contained in the kernel of the conjugation action by $Q$ on $U_Q/Z(U_Q)$.
Since $H\cong \mathrm{PU}(n,1)$, there is a natural surjection
\[
G = \mathrm{SU}(n,1)\to G/C\cong \mathrm{PU}(n,1)\cong H
\]
with finite kernel. The image of $P$ under this surjection is a proper parabolic subgroup of $H$, and hence is conjugate to $Q$. Recall from the proof of Lemma~\ref{lem:SU-normal-subgroups} that the kernel of the $P$ action on $U/Z$ is $CU$, which implies that the kernel of the $Q$ action on $U_Q/Z(U_Q)$ is exactly $U_Q$. Thus
\[
J_P = J_P\cap U_Q = Z(U_Q),
\]
as desired.
\end{proof}

We have reduced the proof to the case
$H\cong\mathrm{PU}(n,1)$ and $J_P=Z(U_Q)$, treated by
Bader--Fisher--Miller--Stover
\cite{BFMS-complex}*{Proposition~6.1}.
Their proof uses the incidence geometry of \emph{chains}, the
boundaries of complex geodesics in $\mathbb{CH}^n$, whose rigidity
goes back to Cartan \cite{Cartan1932}.
They show that $\phi$ preserves this incidence structure almost
everywhere and apply Pozzetti's rigidity theorem
\cite{Pozzetti2015}*{Theorem~1.6} to deduce that $\phi$ is
essentially rational.
This implies that $\rho$ extends to $G$
\cite{Zimmer1984}*{Lemma~5.1.3}.
We will provide an alternative proof of this case by showing that the inversion relation yields essential rationality directly.

\vspace{2mm}
\noindent\textbf{Subclaim 4.}
\emph{$\phi$ is essentially rational.}
\begin{proof}[Proof of the subclaim]
\renewcommand{\qedsymbol}{$\triangle$}
As in the proof of Proposition~\ref{prop:SOboundary_inversion}, we choose $g\in G$ such that $g,g\omega$ are generic, and choose $h\in H$ with $\Phi_A(g) = hJ_A$, so that $\Phi_A(g\omega) = h\widetilde{\omega}J_A$. Consider the translated boundary map
\[
\psi(v,b)\coloneqq (h\widetilde{\omega})^{-1}\cdot\phi(g\omega u(v,b)\cdot y_0).
\]
By definition of genericity, there exists a full-measure subset $U_{g\omega}\subset U$ and a map $j_{g\omega}: U_{g\omega}\to J_P$ such that
\[
\phi(g\omega u(v,b)\cdot y_0) = h\widetilde{\omega}\sigma(v,b)j_{g\omega}(v,b)\cdot x_0\qquad\text{for all }u(v,b)\in U_{g\omega}.
\]
Here, $\sigma: U\to S\cap U_Q$ is the smooth lift of $\tau_P|_U$ from Proposition~\ref{prop:unitouni}. Unraveling the definition of the $\R$-linear map $q:\mathfrak{u}_Q\to \C^{n-1}$ from Subclaim~2, we have
\[
q\bigl(\log\sigma(u(v,b))\bigr)=v\qquad\text{ for all }u(v,b)\in U.
\]
Since $J_P = Z(U_Q)$ and $\ker q=\mathfrak{h}_{2\alpha} = \mathfrak{j}$, the horizontal coordinate $\xi(v,b)$ of $\psi(v,b)$ satisfies
\[
q(\xi(v,b)) = v.
\]
Therefore, writing $L = (q|_{\mathfrak{h}_\alpha})^{-1}$, we have
\[
\xi(v,b) = Lv\qquad\text{for almost every }(v,b).
\]
The parameterization of $\phi$ at $g$ gives
\[
\widetilde{\omega}\cdot \psi(v,b) = h^{-1}\cdot \phi(gu(\iota(v,b))\cdot y_0),
\]
so the inverted horizontal coordinate $\xi'(v,b)$ satisfies
\[
\xi'(v,b) = L\left(\frac{2Rv}{\lVert v\rVert^2 - 2ib}\right)\qquad\text{for almost every }(v,b).
\]
Since $L$ is $\R$-linear, both $\xi$ and $\xi'$ agree almost everywhere with real rational functions of $(v,b)$.

Because $H\cong \mathrm{PU}(n,1)$, we can repurpose the computations preceding Proposition~\ref{prop:SUboundary_inversion} to see that the inversion formula has the form
\[
\xi' = \frac{B\xi}{\lVert \xi\rVert^2 - 2i\zeta},
\]
where $(\xi,\zeta)\in\C^{n-1}\times \R$ are the standard complex hyperbolic coordinates on the target open Bruhat cell, and $B\in \mathrm{GL}_{n-1}(\C)$ is fixed. After clearing denominators, taking the standard real inner product with $i\xi'$ yields
\[
\zeta = -\frac{\langle B\xi, i\xi'\rangle}{2\lVert \xi'\rVert^2}.
\]
This is a real rational expression in $\xi$ and $\xi'$, defined
on a full-measure subset since $v\neq0$ implies $\xi'(v,b)\neq0$. Hence, all coordinates of $\psi$ are essentially rational, which implies the original boundary map $\phi$ is essentially rational as well.
\end{proof}
Thus $\rho$ extends to a continuous homomorphism $G\to H$, completing the proof.

\end{proof}

\subsection{Deduction of Theorem~\ref{thm:main}}
We conclude by deducing
Theorem~\ref{thm:main} from Theorem~\ref{thm:mainAREA}. The $k=\C$ case of Theorem~\ref{thm:main} follows from the $k=\R$ case by restriction of scalars, which we explain in the following remark.

\begin{remark}\label{rem:CtoR}
Given a rich
representation $\rho:\Gamma\to\mathbf H(\C)$, set
\[
\mathbf R=\mathrm{Res}_{\C/\R}\mathbf H,
\qquad
\mathbf L
=\overline{\rho(\Gamma)}^{\,\R\text{-Zar}}
\subseteq\mathbf R.
\]
By $\C$-Zariski density of $\rho(\Gamma)$ and Goursat's lemma,
$\mathbf L$ is adjoint and $\R$-almost simple. For each subgroup $\Gamma_i$ witnessing richness, write $\mathbf H_i
=\overline{\rho(\Gamma_i)}^{\,\C\text{-Zar}}\subsetneq\mathbf H$.
Then
\[
\overline{\rho(\Gamma_i)}^{\,\R\text{-Zar}}
\subseteq
\mathbf L\cap\mathrm{Res}_{\C/\R}\mathbf H_i
\subsetneq\mathbf L.
\]
The last inclusion is strict: otherwise
$\rho(\Gamma)\subseteq\mathbf H_i(\C)$,
contrary to $\C$-Zariski density. Thus $\rho: \Gamma\to\mathbf L(\R)$ remains unbounded and geodesically rich. Applying the real case and composing
with the natural inclusion $\mathbf L(\R)\hookrightarrow\mathbf H(\C)$ gives
the desired extension.
\end{remark}

\begin{proof}[Proof of Theorem~\ref{thm:main}]
Suppose first that $k=\R$.
By Proposition~\ref{prop:rich-gate}, geodesic richness
implies $\tau_P(U)\neq\{e\}$.
Theorem~\ref{thm:mainAREA} therefore gives a continuous
extension of $\rho$ to $G$.
The case $k=\C$ follows from Remark~\ref{rem:CtoR}.
\end{proof}

\end{document}